\documentclass{amsart}
\usepackage[utf8]{inputenc}
\usepackage{fourier}
\usepackage{physics}
\usepackage{amsmath,amssymb,amsthm}
\usepackage{dsfont}
\usepackage{hyperref}
\hypersetup{
    colorlinks=true,
    linkcolor=blue,
    filecolor=magenta,
    urlcolor=cyan,
    pdftitle={Rigorous Hausdorff dimension estimates for continued fractions in R\string^d and applications to dimension spectra},
    pdfauthor={Jacob Brown, Vasileios Chousionis, Dmitriy Leykekhman, Mariusz Urba\'nski},
    pdfpagemode=UseNone
}

\numberwithin{equation}{section}
\newtheorem{thm}{Theorem}[section]
\newtheorem{theorem}[thm]{Theorem}

\newtheorem{lem}[thm]{Lemma}

\newtheorem{exmp}[thm]{Example}
\newtheorem{cor}[thm]{Corollary}
\theoremstyle{definition}

\newtheorem{prop}[thm]{Proposition}
\theoremstyle{definition}

\newtheorem{defn}[thm]{Definition}
\theoremstyle{definition}

\theoremstyle{definition}
\newtheorem{rem}[thm]{Remark}

\newcommand{\cS}{\mathcal{S}}
\newcommand{\f}{\phi}
\newcommand{\ra}{\rightarrow}

\DeclareMathOperator{\Int}{Int}

\newcommand{\N}{\mathbb N}
\newcommand{\R}{\mathbb R}
\newcommand{\Z}{\mathbb Z}

\newcommand{\fs}{\mathcal{S}}
\newcommand{\cfe}{\mathcal{C} \mathcal{F}_E}

\newcommand{\cH}{\mathcal{H}}

\newcommand{\om}{\omega}

\providecommand{\norm}[1]{\left\lVert#1\right\rVert}

\title[Rigorous dimension estimates for continued fractions]
{Rigorous Hausdorff dimension estimates for continued fractions
in $\mathbb{R}^d$ and applications to dimension spectra}

\author[Brown, Chousionis, Leykekhman, Urba\'nski]{Jacob Brown, Vasileios Chousionis, Dmitriy Leykekhman, Mariusz Urba\'nski}
\date{April 2026}

\begin{document}

\begin{abstract}
Using Clifford algebras, we extend the theory of real and complex
continued fractions with full alphabet to arbitrary dimension.
We obtain sharp derivative estimates for the positive eigenfunction
of the corresponding Perron--Frobenius operator and establish that
the optimal bounded distortion constant is four in every dimension.
These estimates allow us to extend the Falk--Nussbaum approach to
arbitrary dimension and obtain rigorous upper and lower bounds for
Hausdorff dimensions. We apply this method to compute sharp,
certified dimension estimates for the full continued fraction
systems in dimensions two, three, four, and five. As further applications,
we establish that the dimension spectra are full in dimensions two
and three.
\end{abstract}

\maketitle

\section{Introduction}

Many fractals are generated by iterative constructions and this is often achieved by composing functions iteratively. One of the key results in the theory of iterated function systems (IFS) is due to Hutchinson \cite{HutchinsonJ_1981}. It asserts that if $\mathcal{S}=\{\phi_i\}_{i =1}^k$ is a set of similitudes which satisfies a separation condition, known as the  open set condition (OSC), and $J$ is the unique compact set such that $J=\cup_{i=1}^k \phi_i(J)$ (frequently called the \textit{limit set} or the \textit{attractor} of $\mathcal{S}$), then the Hausdorff dimension of $J$,
$\dim_{\mathcal{H}}(J)$, is the parameter $ t \in [0,\infty)$ so that
\begin{equation}\label{eq: Hutchinson formula}
\sum_{i =1}^k r_i^t = 1,
\end{equation}
where $r_i \in (0,1)$ are the contraction ratios of the maps $\phi_i$. Using \eqref{eq: Hutchinson formula} one can easily obtain Hausdorff dimensions of several classical fractals such as the classical Cantor set, Sierpinski carpet, the Koch snowflake, etc. However, the dimension theory of \textit{conformal iterated function systems} (CIFS),  where the function system consists of conformal maps which are not necessarily similitudes, is much more complex. In particular, the Hausdorff dimension of conformal fractals cannot in general be obtained via simple analytic closed formulas such as \eqref{eq: Hutchinson formula} and if one is after effective estimates, then one must rely on computations. One of the  classical examples of CIFS is the continued fraction IFS in $\mathbb{R}^d$, which is the main focus of the current manuscript.

To  illustrate the main results of this paper, consider the set of irrational numbers whose continued fraction expansion can only contain digits from a prescribed set $E \subset \N$, i.e.
\begin{equation}
\label{eq:rcf}
J_E=\left\{ [e] : e \in E^{\N}\right\}
\quad\mbox{ where } \quad
[e]=[e_1, e_2, \ldots] = \cfrac{1}{e_1 + \cfrac{1}{e_2 + \ldots}}.
\end{equation}
Quite conveniently, the set $J_E$ is the limit set of the CIFS
$\cfe=\{\phi_e:[0,1] \ra [0,1]\}_{e \in E},$
where
\begin{equation}\label{eq: phi_x}
\phi_{e} (x) = \frac{1}{e+x}.
\end{equation}
Estimating $\dim_{\cH}(J_E)$ for $E \subset \N$ is of particular historical and contemporary interest. The problem first appeared in Jarnik's work \cite{jarnik} during the late 1920s  in relation to \textit{Diophantine approximation} and \textit{badly-approximable numbers}.
For a restricted alphabet, the problem in general does not have a closed-form solution and for almost a century it has been the main example for various computational approaches and techniques. Additionally, rigorous bounds for $\dim_{\cH}(J_E)$ were needed in a seminal work by Kontorovich and Bourgain \cite{bourgain2014zaremba} and follow-up work by Huang \cite{huang} to prove an almost everywhere version of Zaremba's Conjecture. More precisely, lower bounds for $\dim_{\cH}(J_{\{1,2,\dots, 50\}})$ and $\dim_{\cH}(J_{\{1,2,\dots, 5\}})$ were respectively employed in \cite{bourgain2014zaremba} and \cite{huang}.

The simplest case of  $E=\{1,2\}$ received  special attention and became some kind of competition for obtaining the most accurate result possible.
In his original work \cite{jarnik}, Jarnik obtained some rough lower bound estimates for $\dim_{\cH} (J_{\{1,2\}})$, and
over the years, his result was improved and extended in a number of publications \cite{bu1, bu2, cu1, cu2, cu3, falk2018c, falk2021hidden, good, hen1, hentex,  henbook, hen2,  jenktexan,  jenkinson2018rigorous, Pollicott_Vytnova_2022}.
In \cite{jenkinson2018rigorous}, Jenkinson and Pollicott succeeded in obtaining a result with $100$ digits of accuracy, with rigorous error bounds. Several years later, Pollicott and Vytnova in \cite{Pollicott_Vytnova_2022} were able to rigorously estimate $\dim_{\cH} (J_{\{1,2\}})$ with an accuracy of $200$ digits. The former result uses a dynamical determinant and periodic orbits, while the latter uses a different positive-transfer-operator approach. This technique delivers very precise estimates for $\dim_{\cH}(J_E)$ when the alphabet $E$ is quite specific (for example when $E$ is an initial segment of $\N$ or specific arithmetic progressions).

 Recently, Falk and Nussbaum \cite{falk2018c, falk2018new} developed a quite versatile  method that provides rigorous dimension estimates for limit sets arising from continued fraction algorithms, both real and complex. The method also extends to the case of a countable set $E$. In this paper, we extend the method to an arbitrary dimension $d$ and provide explicit formulas for all the parameters necessary to obtain explicit upper and lower estimates. As an illustration, we  compute the Hausdorff dimensions  for dimensions two, three, four, and five for the full alphabet $E_d=\N \times \Z^{d-1}$.

\begin{table}[ht]
\caption{Hausdorff dimension estimates}
\label{table: intro dimensions}
\centering
\vspace{.1in}
\begin{tabular}{|c|c|c|}
\hline
$\mathbb{R}^d$  & $E_d$  &   verified  intervals\\
\hline
$d=2$ & $\N \times \Z$ &  $[
1.855800,1.855848]$\\
\hline
$d=3$ & $\N \times \Z^2$  & $[
2.577350,2.578990]$\\
\hline
$d=4$ & $\N \times \Z^3$ &  $[
3.180, 3.250]$\\
\hline
$d=5$ & $\N \times \Z^4$ &  $[
3.7, 3.9]$\\
\hline
\end{tabular}
\label{table: Hausdorff dimension estimates for $d=2,3,4$}
\end{table}

Another contribution of the current manuscript is to the topic of the dimension spectrum of continued fraction IFS. The dimension spectrum of conformal IFSs has been studied since the mid-1990s. It attracted attention from a number theorists, because in the case of real continued fractions, (cf. \eqref{eq:rcf} and \eqref{eq: phi_x}), $J_A$ is the set of irrational numbers whose continued fraction expansions only contain digits from $A\subset \N$ and is closely related to badly approximable numbers. A natural question is whether the dimension spectrum of continued fractions is full, i.e. whether it coincides with the whole interval $[0,1]$. This problem became known as the Texan conjecture because it was posed independently by Hensley \cite{hentex} and Mauldin-Urbanski \cite{mutex}, who were all based in Texas at that time. The Texan Conjecture was proved by Kesseb\"ohmer and Zhu in \cite{KZ}.

Recently, we introduced a novel and computationally involved approach to this problem and we were able to determine the dimension spectrum of many important conformal fractals. For example, we verified the Texan conjecture for complex continued fractions \cite{Chousionis_Leykekhman_Urbanski_2019}, for  real continued fraction systems with entries restricted to primes, squares, arithmetic progressions, etc \cite{Chousionis_Leykekhman_Urbanski_2020}, and for the Apollonian gasket \cite{chousionis2025dimensionspectrum}. Our approach relies on Lemma \ref{lem: key spectrum lemma}, which requires rigorous and effective dimension estimates for a large collection of subsystems and a sharp estimate for the best distortion constant $K$. In dimensions one and two it has been known to equal four. One of the intermediate contributions of this paper is to establish that $K=4$ in any dimension $d$.

 In \cite{Chousionis_Leykekhman_Urbanski_2019}, we used a similar approach to establish that the dimension spectrum of complex continued fractions is full. Unfortunately, we used a wrong expression and there is a small error in the computations. In this paper, we first fix this mistake and in addition show that  the dimension spectrum of 3D continued fractions is full as well.  All numerical results obtained in this paper were rigorously verified
in Python using Arb interval arithmetic and explicit floating-point
rounding-error bounds. The verification programs, positive nodal
witnesses, and certificate reports are publicly available in the
\texttt{Continued Fractions Rd} directory of the
\href{https://github.com/dmitriyleykekhman683/Rigourous-Hausdorff-dimesnions.-Examples-}{accompanying GitHub repository}.
The supplied replay scripts allow independent verification of the
dimension enclosures and all numerical conditions used in the
dimension-spectrum proofs.

The rest of the paper is organized as follows. Section \ref{sec: preliminaries} introduces the main concepts and tools necessary for our analysis below. It also states Lemma \ref{lem: key spectrum lemma} which is the key result for establishing the  dimension spectrum. In Section \ref{sec: cont fraction in Rd} we formally introduce  $d$-dimensional continued fraction IFS and the Perron-Frobenius operator.  For ease of presentation, we describe the numerical method in detail in the simplest case of one-dimensional continued fraction IFS in Section \ref{sec: 1d cont}. Then in Section \ref{sec: complex}, we move to the complex case, which illustrates most ideas used in the general $d$-dimensional case later. In Section \ref{sec: Dimension spectrum 2D} we provide a corrected argument showing the fullness of the dimension spectrum in 2D. The central part of the paper is  Section \ref{sec: Rd contro frac}, where we consider the general case of $d$-dimensional continued fraction IFS. There  we derive explicit estimates for all essential parameters required for our numerical method, including  explicit estimates for the first and second order derivatives of the leading eigenfunction of the Perron-Frobenius operator and also establish
that the best distortion constant is equal to four in any dimension $d$. As one application of the results in Section \ref{sec: Rd contro frac}, we obtain estimates for the Hausdorff dimensions in the dimensions two, three, four, and five and as a second application we establish that the dimension spectrum is full in three dimensions as shown in Section \ref{sec: dimension spectrum in R3}.

\section{Preliminaries}\label{sec: preliminaries}

We start by introducing some necessary background on conformal iterated function systems. Let $X$ be a compact metric space. An iterated function system (IFS) on $X$ is a countable family $\cS=\{\phi_{e}:X \to X\}_{e \in E}$ of injective contractions whose Lipschitz constants are bounded by a common $s\in(0,1)$.
We also allow uniform eventual contraction: there are $C\ge1$ and
$s\in(0,1)$ such that
\[
 \operatorname{Lip}(\phi_\omega)\le Cs^{|\omega|},
 \qquad \omega\in E^*.
\]
Grouping words into blocks of a sufficiently large fixed length gives
a uniformly contracting system with the same limit set for each
subalphabet; its pressure is the original pressure multiplied by the
block length. The continued fraction systems below satisfy this
condition for blocks of length two.

If $\om \in E^*:=\bigcup_{n=0}^\infty E^n$, we denote by $|\om|$  the unique integer
$n \geq 0$ such that $\om \in E^n$, and we call $|\om|$ the {\em length} of
$\om$. If $\om \in E^\N$ or $|\om|\ge n$ we let $
\om |_n:=\om_1\ldots \om_n\in E^n.
$ Given $\om=(\om_1,\ldots,\om_n) \in E^n$ we denote
$\phi_{\om}=\phi_{\om_1} \circ \dots \phi_{\om_n}.$
For $\omega\in E^{\mathbb N}$, the sets
$\{\phi_{\omega|_n}(X)\}_{n=1}^{\infty}$ form a decreasing
sequence of nonempty compact sets. Since
\[
\operatorname{diam}(\phi_{\omega|_n}(X))
\le Cs^n\operatorname{diam}(X)\longrightarrow0,
\]
their intersection consists of a single point, denoted by
$\pi(\omega)$.
The set
$$
J=J_\cS:=\pi(E^{\mathbb N})
$$
will be called the {\it limit set} \index{limit set} (or {\it attractor}) \index{attractor} of the IFS $\cS$.

\begin{defn}
\label{cifs}
Let $X\subset\mathbb R^d$ be compact and connected, with
nonempty interior, $X=\overline{\Int(X)}$, and the uniform interior
cone condition. We use conformal in the real sense: the derivative
is a nonzero scalar multiple of an orthogonal matrix, and maps that
reverse orientation are permitted. An IFS $\cS=\{\phi_e:X \to X\}_{e \in E}$ is called {\it conformal}  if the following conditions are satisfied.
\begin{itemize}
\item \label{cgdmsiii} There exists an open and connected
set $W \supset X$ such that the maps
$\f_e, e \in E,$ extend to $C^1$ conformal diffeomorphisms of $W$ onto their images.
We assume a common exponent $\eta\in(0,1]$ and a constant $L$ such that
\[
 \left|\log\|D\phi_e(x)\|-\log\|D\phi_e(y)\|\right|
 \le L|x-y|^\eta,\qquad x,y\in X,\ e\in E.
\]
Together with eventual contraction, this uniform regularity condition
implies the bounded distortion property below by summing along the
suffixes of a word.
\item ({\it Open Set Condition} or {\it OSC}). \index{open set condition} For all $i,j\in
E$, $i\ne j$,
$$
\phi_i(\Int(X)) \cap \phi_j(\Int(X))= \emptyset.
$$
\end{itemize}
\end{defn}
 \textit{Bounded Distortion Property(BDP)}: there exists some constant $K \geq 1$ depending only on $\cS$ such that
\begin{equation}\label{bdp}
K^{-1}\le\frac{|\f'_\om(p)|}{|\f'_\om(q)|}\le K
\end{equation}
for every $\om\in E^*$ and every pair of points $p,q\in X$. Given $\om \in E^*$, we let
$$
\|\phi'_{\om}\|_\infty:=\max_{x \in X}|\phi'_{\om}(x)|.
$$
The chain rule and \eqref{bdp}  imply
that if $\om=\tau \upsilon$ for some $\tau, \upsilon \in E^*$, then
\begin{equation}\label{quasi-multiplicativity1}
K^{-1} \|\f'_{\tau}\|_\infty \, \|\f'_{\upsilon}\|_\infty \le
\|\f'_\om\|_\infty \le \|\f'_{\tau}\|_\infty \,
\|\f'_{\upsilon}\|_\infty.
\end{equation}
For $t\ge 0$ and $n \in \N$, let
\begin{equation}\label{zn}
Z_n(\cS,t):=Z_{n}(t) := \sum_{\om\in E^n} \|\phi'_\om\|^t_\infty.
\end{equation}
Note that \eqref{quasi-multiplicativity1} implies that
\begin{equation}
\label{zmn}
Z_{m+n}(t)\le Z_m(t)Z_n(t),
\end{equation}
and consequently the
sequence $\{\log Z_n(t)\}_{n=1}^\infty$ is subadditive. Therefore, the limit
$$
P_\mathcal{S}(t):=P(t):=\lim_{n \to  \infty}  \frac{ \log Z_n(t)}{n}=\inf_{n \in \N} \frac{ \log Z_n(t)}{n}
$$
exists and it
is called the {\em topological pressure} of the system $\mathcal{S}$ evaluated at the parameter $t$. We also define two special parameters related to topological pressure;
$$\theta(\cS):=\theta=\inf\{t \geq 0: P(t) <+\infty\}\quad \mbox { and }\quad h(\cS):=h=\inf\{t \geq 0: P(t)\leq 0\}.$$
The parameter $h(\cS)$ is known as \textit{Bowen's parameter}.
For a countable alphabet the pressure need not have a zero, so this
definition does not assume the existence of such a zero.

It is well known that $t \mapsto P(t)$  is decreasing on $[0,+\infty)$ with $\lim _{t \ra +\infty} P(t)= -\infty$, and it is convex and continuous on the interior of $\{t \geq 0: P(t)<\infty\}$, see e.g. \cite[19.4.6]{UrbanskiRoyMunday+2022}. Moreover
\begin{equation}
\label{thetaz}
\theta({\cS}):=\theta=\inf\{t \geq 0: P(t)<\infty\}=\inf\{t \geq 0: Z_1(t)<\infty\},
\end{equation}
and for $t \geq 0$
\begin{equation}
\label{presz1}
P(t)<+\infty \mbox{ if and only if }Z_1(t)<+\infty.
\end{equation}
The proofs of these facts can be found in \cite[Proposition 7.5]{CTU} and \cite[Lemma 3.10]{Chousionis_Leykekhman_Urbanski_2019}. We also use finite approximation of pressure:
\begin{equation}\label{eq: finite approximation pressure}
 P_E(t)=\sup_{\substack{F\subset E\\ F\text{ finite},\ F\ne\varnothing}}P_F(t).
\end{equation}
Indeed, bounded distortion gives
$P_F(t)\ge n^{-1}(\log Z_n(F,t)-t\log K)$.
First exhaust $E$ by finite alphabets, then let $n\to\infty$.
If $Z_1(E,t)=\infty$, the same inequality with $n=1$ gives
infinite pressure on both sides. In addition we have the following result
\begin{thm}
\label{721}
For conformal IFS $\mathcal{S}$, we have
$$
h(\fs)= \dim_{\mathcal{H}}(J_\mathcal{S})
= \sup \{\dim_\cH(J_F):  \, F \subset E \, \mbox{finite} \, \}.
$$
\end{thm}
For the proof see \cite[Theorem 7.19]{CTU} or \cite[Theorem 4.2.13]{Mauldin_Urbanski_2003}.

\subsection{Dimension spectrum of IFS}
Let $\mathcal{S}=\{\phi_e:X \to X\}_{e \in E}$ be a CIFS. If $F \subset E$ we will let $\cS_F=\{\phi_i: X \to X\}_{i \in F}$ and we will denote $J_{\cS_F}:=J_F$. We will also denote $P_{\cS_F}:=P_F$. Recall that the dimension spectrum of $\cS$  is defined as
$$DS(\cS)=\{\dim_{\cH}(J_F):F \subset E\}.$$
We now recall some facts from \cite{Chousionis_Leykekhman_Urbanski_2019} that will be essential in our approach. We say that a well ordering $\prec$ on the alphabet $E$ is {\em natural} (with respect to $\cS$) if
$$a \prec b \implies \| \f_a'\|_\infty \geq \| \f_b'\|_\infty.$$
Moreover, if $E=\{e_n\}_{n \in \N}$ is an enumeration respecting $\prec$ we will let
$$
I(m)=\{e_1,\dots,e_m\}.
$$
The following result will be used repeatedly in our proof (see \cite[Prop.~6.17]{Chousionis_Leykekhman_Urbanski_2019} for the proof).
\begin{lem}\label{lem: key spectrum lemma}
Let $\cS=\{\f_e: X \to X\}_{e \in E}$ be a CIFS. Let $K$ be as in \eqref{bdp} and let $E=\{e_n\}_{n \in \N}$ be an enumeration of $E$ according to a natural order $\prec$.
Suppose $0\le t_1<t_2$, $k_0\ge1$, and, for every $k\ge k_0+1$,
\begin{equation}\label{eq: condition on N}
K^{2t_2}\|\phi'_{e_k}\|^{t_2}_\infty
\le\sum_{n=k+1}^\infty\|\phi'_{e_n}\|_\infty^{t_2}.
\end{equation}
Assume also that
\begin{equation}\label{eq: definition pressure}
P_{I(k_0)}(t_1)\le0,
\end{equation}
where $I(k_0)=\{e_1,\ldots,e_{k_0}\}$.
Then
$[t_1,\min\{t_2,h(\mathcal S)\}]\subset DS(\mathcal S)$
whenever this interval is nonempty. In particular, if
$t_2\le h(\mathcal S)$, the conclusion is
$[t_1,t_2]\subset DS(\mathcal S)$.
The tail inequality is required at every subsequent index, not just
at $k=k_0+1$.
\end{lem}
When applying the lemma to a subalphabet, the enumeration and
the initial segment $I(k_0)$ refer to that subalphabet.

Thus in order to apply Lemma \ref{lem: key spectrum lemma}, we require:
\begin{enumerate}
\item Sufficiently sharp estimate for the best distortion constant $K$
\item Flexible and sufficiently accurate method for estimating the Hausdorff dimensions (from above and below) of various subsystems of the continued fraction IFS.
\end{enumerate}
In \cite[Rem.~6.7]{Mauldin_Urbanski_1996} it has been shown that for
one-dimensional real and two-dimensional complex continued
fraction systems
 the best distortion constant  $K=4$. One intermediate goal of this paper is to show that $K=4$ also holds for higher dimensions as well. For estimating the Hausdorff dimensions of various subsystems of the continued fraction IFS we use the approach of Falk--Nussbaum \cite{falk2018c}, which we will extend to arbitrary dimension $d$.
We describe this method in detail in the following sections.

\section{$d$-dimensional continued fractions IFS}\label{sec: cont fraction in Rd}

A classical example of IFS (even conformal IFS) is $d$-dimensional continued fractions, which is the main topic of the current paper.
The  $d$-dimensional continued fractions IFS is defined as follows
\begin{defn}[$d$-dimensional real Continued Fractions IFS]
 The $d$-dimensional continued fraction IFS, denoted $\cfe$, consists of the maps
\begin{equation}\label{def:phi_e}
   \left\{\phi_e:X \rightarrow X\  | \ e \in E_d:= \N \times \Z^{d-1}, \ \phi_e( x) = \frac{x+ e}{| x+e|^2} \right\},
\end{equation}
where
$$
X = \left\{ x \in \R^d : | x -v_{1/2}| \leq \frac{1}{2}\right\}\quad \text{with} \quad v_{1/2} =(1/2,0,...,0).
$$
\end{defn}
In \cite[Sec.~5.1]{chousionis2025rigoroushausdorffdimensionestimates}, we have established that the $d$-dimensional continued fractions IFS
satisfies the following properties:
\begin{lem}\label{lem: X to X}
For each $e \in E_d$, $\phi_e:X \rightarrow X$.
\end{lem}
\begin{cor}\label{Cor: X to X}
    The proof of Lemma \ref{lem: X to X} basically only uses the property $x_1+e_1\geq 1$.
    Thus, for every $e\in E_d$, $\phi_e:H\to X$, where $H=[0,1]\times [-1/2,1/2]^{d-1}$.
\end{cor}
\begin{lem}[Open set condition]
For any $ e_i,e_j \in E_d$ with $e_i \neq e_j$,
$$ \phi_{e_i}(\Int(X)) \cap \phi_{e_j}(\Int(X)) = \emptyset.$$
\end{lem}
For completeness, these facts can be checked directly. If $y=x+e$
with $x\in H$, then $y_1\ge1$ and
\[
 \left|\frac{y}{|y|^2}-v_{1/2}\right|^2
 =\frac14+\frac{1-y_1}{|y|^2}\le\frac14.
\]
This proves both Lemma \ref{lem: X to X} and Corollary
\ref{Cor: X to X}. The translated open balls $\Int(X)+e$ are
pairwise disjoint, since their centers have distance at least one.
Euclidean inversion is injective on their union, which proves the
open set condition.

One-step uniform contraction fails at the digit $(1,0,\ldots,0)$,
whose derivative has norm one at $0$. The needed contraction holds
after two steps. For $a,b\in E_d$, the chain rule and inversion give
\[
 \|D(\phi_a\circ\phi_b)(x)\|
 =\frac1{|a|^2|x+b+a/|a|^2|^2}
 \le\frac1{|a|^2+2a_1+a_1^2/|a|^2}\le\frac14,
 \qquad x\in H.
\]
Here the first coordinate of $x+b+a/|a|^2$ is at least
$1+a_1/|a|^2$, and $|a|^2+2+|a|^{-2}\ge4$.
Convexity of $H$ gives the corresponding Lipschitz bound.
The branches are smooth conformal diffeomorphisms on the common
neighborhood $\{x_1>-1/4\}$ of $X$, where their logarithmic
derivative norms have uniformly bounded gradients. Balls satisfy
the cone condition. Thus $\cfe$ satisfies the conformal IFS
hypotheses with uniform eventual contraction, as explained in
Section \ref{sec: preliminaries}.

\subsection{Numerical method}

Our numerical method estimates Hausdorff dimensions by
approximating the spectral radius of a Perron--Frobenius
operator. For a nonempty subalphabet $E\subseteq E_d$
and a parameter $t\ge0$ satisfying
$\sum_{e\in E}\|\phi'_e\|_\infty^t<\infty$,
define $F_t:C(X)\to C(X)$ by
\begin{equation}\label{eq: Perron_Frobenius_1D}
 F_t(g)(x) = \sum_{e \in E} \norm{\phi'_e(x)}^t g(\phi_e(x)),
\end{equation}
with $\phi_e$ given in \eqref{def:phi_e}. It is easy to see that for the continued fraction case
$$
\|\phi'_e(x)\|=\frac{1}{|x+e|^2}.
$$
For a finite alphabet this summability condition holds for every
$t\ge0$. For the full alphabet $E_d$ it holds precisely when
$t>d/2$, because $\|\phi'_e\|_\infty$ is comparable to $|e|^{-2}$.
For such parameters the operator is bounded and positive on both
$C(X)$ and $C(H)$.
On $C(X)$, positivity and bounded distortion imply
\[
 K^{-t}Z_n(E,t)\le\|F_t^n\mathbf1\|_\infty
 =\|F_t^n\|\le Z_n(E,t).
\]
Taking $n$th roots gives
\begin{equation}\label{eq: pressure spectral radius}
 r(F_t)=e^{P_E(t)}.
\end{equation}
The operator on $C(H)$ has the same nonzero spectrum. Indeed, it
factors as restriction to $X$ followed by the transfer formula on
$H$; reversing these two factors gives the operator on $C(X)$.
For the full alphabet, bounded distortion gives
$P_{E_d}(t)\ge\log Z_1(E_d,t)-t\log K\to\infty$ as
$t\downarrow d/2$. Thus its pressure has a unique zero
$h_d>d/2$.

Our method is essentially the Falk-Nussbaum approach \cite{falk2018c}.
The main steps for construction of the finite-dimensional approximation of $F_t$ consist of:
\begin{enumerate}
\item Discretizing $C(X)$ or $C(H)$.
\item Composition of $F_t$ with nodal interpolation onto the discretized space.
\item  Assembling  (efficiently) the finite-dimensional approximation of the Perron-Frobenius operator $F^h_t$.
\item Computing the spectral radius of $F^h_t$.
\item Obtaining rigorous two-sided estimates for the spectral radius.
\end{enumerate}

\begin{rem}
There are many attractive choices available for discretizing $C(X)$, for instance, collocation method, global polynomial approximation \cite{Babenko_1978, Pollicott_Vytnova_2022}, piecewise polynomial approximation \cite{falk2021hidden}, $B$-splines, etc. Here we present a flexible approach that can be easily extended to higher dimensions and other examples.
\end{rem}

\section{Review of 1D continued fractions IFS}\label{sec: 1d cont}

For ease of presentation we review the 1D case in detail, since many steps and ideas can be extended to $d$ dimensions rather straightforwardly.
In 1D real continued fractions are given by the maps $\phi_e:[0,1]\to [0,1]$, where
$$
\phi_e(x)=\frac{1}{x+e}
$$
 with $e\in E_1:= \mathbb{N}=\{1,2,\dots\}$. It is clear that
$$
|\phi'_e(x)|=\frac{1}{(x+e)^2}.
$$

\subsection{Numerical approximation}\label{sec: numerical falk nussbaum}
The numerical approach was initially proposed in \cite{falk2018c}. To describe the method, we
 let $S^1_N$ denote the space of Lagrange piecewise linear elements on  $X=[0,1]$, i.e.
 $$
S^1_N=\{v\in C^0([0,1])\ :\  v\mid_{\tau_j}\in \mathbb{P}_1(\tau_j) \},
$$
where
$$
0=x_1<x_2<\cdots<x_{N+1}=1\quad \text{and}\quad \tau_j=[x_j,x_{j+1}].
$$
Thus,
$$
X=[0,1]=\cup_{j=1}^N\tau_j
$$
In the piecewise linear case any element from $S^1_N$ is uniquely determined by its  values at the nodes  $\{x_j\}_{j=1}^{N+1}$.  For convenience we will use the standard nodal basis functions   $\{\psi_i(x)\}_{i=1}^{N+1}$ satisfying
$$
\psi_i(x_j)=\delta_{ij}=
\begin{cases}
1\quad i=j\\
0\quad i\neq j \end{cases}
i,j=1,2,\dots, N+1.
$$
The main idea is an approximation of the Perron-Frobenius operator $F_t$ with the finite-dimensional operator  $F^N_t$ by composing its action with nodal interpolation onto $S^1_N$. Since any function $v_N(x)\in S^1_N$ is of the form
$$
v_N(x)= \sum_{j=1}^{N+1} c_j\psi_j(x)
$$
for some $c_j\in \mathbb{R}$ and
using that the operator $F_t$ is linear, from
\eqref{eq: Perron_Frobenius_1D}, we obtain
\[
 (F_tv_N)(x)
=\left[F_t\left(\sum_{j=1}^{N+1}c_j\psi_j\right)\right](x)
 =\sum_{j=1}^{N+1}c_j(F_t\psi_j)(x)=\sum_{j=1}^{N+1}c_j\left(
       \sum_{e\in E}\|\phi'_e(x)\|^t\psi_j(\phi_e(x))\right).
\]
Letting $x=x_k$ in the above expression, we obtain
\[
 (F_tv_N)(x_k)
=\left[F_t\left(\sum_{j=1}^{N+1}c_j\psi_j\right)\right](x_k)=\sum_{j=1}^{N+1}c_j\left(
       \sum_{e\in E}\|\phi'_e(x_k)\|^t\psi_j(\phi_e(x_k))\right).
\]
For each pair $(e,k)$ choose $i=i(e,k)$ such that
$\phi_e(x_k)=y_i^e\in\tau_i$. The barycentric coordinates below
depend on both $e$ and $k$; we suppress the latter index to retain
the notation. Write
$$
y^e_i = \lambda^e_ix_i+ (1-\lambda^e_i)x_{i+1},
$$
where $\lambda^e_i$ and $1-\lambda^e_i$ are the barycentric coordinates of the point $y^e_i$ in the interval $\tau_i=[x_i,x_{i+1}]$,  changing the order of summations (for now we take $E$ finite, so convergence causes no issue), we have
\begin{equation}\label{eq: derive linear}
\begin{aligned}
(F_tv_N)(x_k)&=\sum_{e \in E}\left(\sum_{j=1}^{N+1} c_j \norm{\phi'_e(x_k)}^t \psi_j(y^e_i)\right)\\
&=\sum_{e \in E}\left(\sum_{j=1}^{N+1} c_j \norm{\phi'_e(x_k)}^t \psi_j\left(\lambda^e_ix_i+ (1-\lambda^e_i)x_{i+1}\right)\right)\\
&=\sum_{e \in E}\left(\sum_{j=1}^{N+1} c_j \norm{\phi'_e(x_k)}^t \left(\lambda^e_i\psi_j(x_i)+ (1-\lambda^e_i)\psi_j(x_{i+1})\right)\right)\\
&=\sum_{e \in E}\norm{\phi'_e(x_k)}^t\left( \lambda^e_ic_i+(1-\lambda^e_i)c_{i+1}\right),
\end{aligned}
\end{equation}
where we used the linearity of $\psi_j$ on $\tau_i$.
Hence, taking into consideration the definition of $\phi_e(x)$, we have
\begin{equation}\label{eq: action of F on ck}
(F_tv_N)(x_k) = \sum_{e \in E}\frac{1}{|e+x_k|^{2t}}\left( \lambda^e_ic_i+(1-\lambda^e_i)c_{i+1}\right),
\end{equation}
which gives us the matrix of the approximation $F^N_t=\mathcal I_NF_t\vert_{S^1_N}$ to the Perron-Frobenius operator $F_t$, where for any  fixed $e\in E$ and each row $k$  the contributions to $i$-th and   $(i+1)$-th columns are $\frac{\lambda^e_i}{|e+x_k|^{2t}}$
and $\frac{1-\lambda^e_i}{|e+x_k|^{2t}}$, respectively.

\subsubsection{Assembling the matrix}
In order to assemble the matrix, one technical problem is to locate the interval $\tau_i$ that contains $\phi_e(x_k)$ for each $k=1,2,\dots,N+1$ and a given $e\in E$. This step in array-oriented languages such as Matlab or Python can be done very efficiently.

\subsection{Two-sided estimates}
For any $v\in C([0,1])$ we can define an interpolation operator $\mathcal{I}_N:C([0,1])\to S^1_N$ given by
\begin{equation}    \label{eq:1D interpolant}
\mathcal{I}_Nv(x)= \sum_{j=1}^{N+1} v(x_j)\psi_j(x).
\end{equation}
The operator $\mathcal{I}_N$ is linear and, for $v\in C^2([0,1])$, satisfies the following approximation estimate
\begin{equation}    \label{eq:1D interpolant approximation local}
\|\mathcal{I}_Nv-v\|_{L^\infty(\tau_j)}\le \frac{1}{2}\sup_{x\in \tau_j}|(x-x_j)(x_{j+1}-x)| \|v''\|_{L^\infty(\tau_j)}\le \frac{|\tau_j|^2}{8}\|v''\|_{L^\infty(\tau_j)}.
\end{equation}
Thus if we denote by
$$
h=\max_j |\tau_j|,
$$
taking the supremum over all intervals, we obtain
\begin{equation}    \label{eq:1D interpolant approximation}
\|\mathcal{I}_Nv-v\|_{L^\infty([0,1])}\le  \frac{h^2}{8}\|v''\|_{L^\infty([0,1])}.
\end{equation}
In \cite[Thm.~3.1]{falk2018c}, the following key result was established
\begin{theorem}\label{thm: 3.1 from Fall_Nussbaum_1D}
    For a nonempty finite alphabet and $t\ge0$, $F_t$ has a strictly
positive smooth eigenfunction $v_t$, unique after the normalization
$v_t(0)=1$, with
    $$
    F_tv_t = \lambda_tv_t\quad \text{with}\quad \lambda_t=r(F_t),\ \text{the spectral radius of $F_t$.}
    $$
    Furthermore, the map $t\to \lambda_t$ is strictly decreasing and continuous, and for every integer $p\ge1$ and $x\in[0,1]$
    $$
    0\le (-1)^pD^p v_t(x)\le 2t(2t+1)\cdots(2t+p-1)v_t(x).
    $$
     Finally, the Hausdorff dimension of the
limit set is the unique value of $t$ with $\lambda_t=1$.
\end{theorem}

\begin{rem}
Actually, the original Theorem 3.1 in  \cite{falk2018c} gives more precise estimates for the dependence of the derivatives of $v_t$ and the alphabet, however, for our applications and to illustrate the ideas the above result is more than sufficient. At $t=0$, the assertions follow directly from
$v_0\equiv1$ and $\lambda_0=\#E$.
\end{rem}
We are primarily interested in the cases $p=1$ and $p=2$, for which we have the estimates
$$
 |v'_t(x)|\le 2tv_t(x)\quad \text{and}\quad  0\le v''_t(x)\le 2t(2t+1)v_t(x).
$$
The first derivative estimate using
that for any $x,y\in[0,1]$
\begin{equation}\label{eq: 1d argument using log}
\log \frac{v_t(y)}{v_t(x)}=\log{v_t(y)}-\log{v_t(x)}=\int_x^y \frac{d}{ds} \left( \log{v_t(s)}\right)ds=\int_x^y \frac{v'_t(s)}{v_t(s)}ds \le  2t|x-y|,
\end{equation}
 gives us
 $$
 v_t(y)\le e^{2t|x-y|}v_t(x).
 $$
Using it and the estimate for the second derivative, we obtain that for any $x\in[0,1]$
\begin{equation}\label{eq: interpolant estimate 1D}
\begin{aligned}
|v_t-\mathcal I_Nv_t|(x)
&\le\frac{h^2}{8}\sup_{y\in\tau_j}|v_t''(y)|\\
&\le2t(2t+1)\frac{h^2}{8}\sup_{y\in\tau_j}v_t(y)\\
&\le e^{2th}2t(2t+1)\frac{h^2}{8}v_t(x),\qquad x\in\tau_j.
\end{aligned}
\end{equation}
The suprema are over the interval containing $x$, whose length is
at most $h$. Thus we can express the error between interpolant and function at arbitrary point $x$ in terms of the value of the function at exactly  the same point $x$, which is important in the following analysis.

Define a constant
$$
C_{t,h}:=\frac{t(2t+1)}{4}h^2e^{2th}.
$$
Using the definition of $F_t$ and the estimate \eqref{eq: interpolant estimate 1D}, we have
$$
\begin{aligned}
\left|F_t(v_t)(x)-F_t(\mathcal{I}_Nv_t)(x)\right|=\left|F_t(v_t-\mathcal{I}_Nv_t)(x)\right|&\le  \sum_{e \in E} \|\phi'_e(x)\|^t |v_t-\mathcal{I}_Nv_t|(\phi_e(x))\\
&\le C_{t,h}\sum_{e \in E} \|\phi'_e(x)\|^t v_t(\phi_e(x))\\
&= C_{t,h}F_t(v_t)(x).
\end{aligned}
$$
Positivity therefore gives the two inequalities
\[
 (1-C_{t,h})F_tv_t\le F_t(\mathcal I_Nv_t)
 \le(1+C_{t,h})F_tv_t.
\]
In particular, provided $h$ is so small that $C_{t,h}<1$, these imply
$$
(1+C_{t,h})^{-1} F_t(\mathcal{I}_Nv_t)(x)\le F_t(v_t)(x)\le(1-C_{t,h})^{-1} F_t(\mathcal{I}_Nv_t)(x),
$$
which gives us the desired two-sided estimate since $\mathcal{I}_Nv_t\in S^1_N$.

More precisely, let $M_t^h$ be the nonnegative matrix with entries
\[
 (M_t^h)_{kj}=\sum_{e\in E}|x_k+e|^{-2t}\psi_j(\phi_e(x_k)),
 \qquad u_j=v_t(x_j)>0.
\]
Evaluation at the nodes gives
$(1-C_{t,h})\lambda_tu\le M_t^hu\le(1+C_{t,h})\lambda_tu$.
Consequently, if $C_{t,h}<1$,
\begin{equation}\label{eq: matrix spectral certificate}
 \frac{r(M_t^h)}{1+C_{t,h}}\le\lambda_t
 \le\frac{r(M_t^h)}{1-C_{t,h}}.
\end{equation}
For any positive vector $w$, the positive-matrix comparison gives
\begin{equation}\label{eq: collatz certificate}
 \min_j\frac{(M_t^hw)_j}{w_j}\le r(M_t^h)
 \le\max_j\frac{(M_t^hw)_j}{w_j}.
\end{equation}
These inequalities do not require irreducibility of the matrix.
To make numerical bounds rigorous, the matrix-vector products and
ratios must include controlled rounding errors. The finite-alphabet
assumption above is removed, for summable parameters, by the
exhaustion argument in Section \ref{sec: Rd contro frac}.

\section{Complex (2D continued fractions)}\label{sec: complex}
The classical complex continued fraction system is given by the
holomorphic maps below. To distinguish it from the real inversion
system in \eqref{def:phi_e}, we denote its branches by $\theta_e$.
Identifying $\mathbb R^2$ with $\mathbb C$, the original real branches
are
\[
 \phi_e(z)=\frac1{\bar z+\bar e},\qquad
 \theta_e(z)=\frac1{z+e}=\overline{\phi_e(z)}.
\]
For a nonempty alphabet $E\subseteq E_2$, we write
\[
(F_tg)(z)=\sum_{e\in E}|z+e|^{-2t}g(\theta_e(z)),
\]
whenever the corresponding summability condition holds.

Their one-branch derivative norms agree, but their compositions on
arbitrary subalphabets need not agree. In this section and the next,
$F_t$ denotes the Perron--Frobenius operator for $\theta_e$.
The holomorphic system consists of the maps
$$
\theta_e(z)=\frac{1}{z+e},
$$
where $z\in D_{1/2}$
with
$$
D_{1/2}=\{z\in \mathbb{C}\ \mid \ |z-1/2|\le 1/2 \}\quad \text{and}\quad e\in E_2:=\mathbb{N}+ i\mathbb{Z}.
$$
Denote by $\mathcal S$ this IFS and by $J_{\mathcal S}$ its limit set.
Since
$$
|\theta'_e(z)|=\frac{1}{|z+e|^2},
$$
and the maximum is attained where $|z+e|$ is minimized, i.e.
$$
\|\theta'_e\|_{\infty}=\frac{1}{(|e+1/2|-1/2)^2},
$$
which is easy to see by considering the distance from $z$ to $-e$, the distance between centers $-e$ and $1/2$ is $|-e-1/2|=|e+1/2|$ and since $D_{1/2}$ is a disc of radius $1/2$ the minimum is  $|e+1/2|-1/2$ and  the maximum is $|e+1/2|+1/2$. This allows us to show that
\begin{equation}\label{eq: one step 4}
\frac{\sup_{z\in D_{1/2}} |\theta'_e(z)|}{\inf_{z\in D_{1/2}} |\theta'_e(z)|} =\frac{(|e+1/2|+1/2)^2}{(|e+1/2|-1/2)^2}\le 4.
\end{equation}
This follows by letting $r=|e+1/2|$ and observing that $r\geq 3/2$ since $\Re(e) \geq 1$. Thus
$$
\left( \frac{r+1/2}{r-1/2}\right)^2=\left( 1+\frac{1}{r-1/2}\right)^2\le 2^2=4.
$$
The equality is achieved for $r=3/2$, that is, $e=1$.

\subsection{Best Distortion constant}

Although the result that best distortion constant equals 4 is established in \cite[Rem.~6.7]{Mauldin_Urbanski_1996}, here we present an argument adapted to the complex-number case. As we will see below, the following argument can be  extended to the $d$-dimensional case with minor changes.

Noticing  that the estimate \eqref{eq: one step 4} only uses $\Re(e) \geq 1$,  we can show that the best distortion constant estimate for the complex continued fraction IFS (i.e. the supremum over all possible words $\omega$ of arbitrary size),
$$
K:=\sup_{n\in \mathbb{N}}\sup_{\omega\in E_2^n}\frac{\sup_{z\in D_{1/2}} |\theta'_\omega(z)|}{\inf_{z\in D_{1/2}} |\theta'_\omega(z)|}=4,
$$
as well.
Using that any M\"{o}bius transformation
$$
z\to \frac{az+b}{cz+d},\quad a,b,c,d\in \mathbb{C},\quad ad-bc\neq 0.
$$
can be represented by a matrix
$$
\left(
\begin{array}{cc}
    a & b \\
    c & d
\end{array}
\right)
$$
the composition of the M\"{o}bius maps corresponds to the matrix multiplications. Thus, for any word of size $m$, i.e. $\omega=(\omega_1,\dots, \omega_m)$, the composition of the continued fractions
$$
\theta_\omega(z) = \left(\theta_{\omega_1}\circ\theta_{\omega_2}\circ\cdots\circ \theta_{\omega_m}\right)(z)
$$
can be computed by using the corresponding matrix multiplication
$$
M_1M_2\cdots M_m=\left(
\begin{array}{cc}
    0 & 1 \\
    1 & \omega_1
\end{array}
\right)\left(
\begin{array}{cc}
    0 & 1 \\
    1 & \omega_2
\end{array}
\right)\cdots
\left(
\begin{array}{cc}
    0 & 1 \\
    1 & \omega_m
\end{array}
\right).
$$
By induction, we have
\begin{equation}\label{eq: formula phi_omega}
\theta_\omega(z)=\frac{p_{m-1}(\omega)z+p_{m}(\omega)}{q_{m-1}(\omega)z+q_{m}(\omega)},
\end{equation}
where
$$
p_{0}(\omega)=0,\quad p_{1}(\omega)=1,\quad p_{k}(\omega)=\omega_kp_{k-1}(\omega)+p_{k-2}(\omega),\quad 2\le k\le m
$$
and
$$
q_{0}(\omega)=1,\quad q_{1}(\omega)=\omega_1,\quad q_{k}(\omega)=\omega_kq_{k-1}(\omega)+q_{k-2}(\omega),\quad 2\le k\le m.
$$
Since
$$
q_{k}(\omega)p_{k-1}(\omega)-p_{k}(\omega)q_{k-1}(\omega)=-\left(q_{k-1}(\omega)p_{k-2}(\omega)-p_{k-1}(\omega)q_{k-2}(\omega)\right)=\pm 1
$$
from \eqref{eq: formula phi_omega}, we have
$$
|\theta'_\omega(z)|=\frac{1}{|q_{m-1}(\omega)z+q_{m}(\omega)|^2}=\frac{1}{|q_{m-1}(\omega)|^2}\frac{1}{\left|z+\frac{q_{m}(\omega)}{q_{m-1}(\omega)}\right|^2}
$$
If for some $k$,
$$
\Re\left(\frac{q_{k}(\omega)}{q_{k-1}(\omega)} \right ) \geq 1\quad \Rightarrow\quad 0<\Re\left(\frac{q_{k-1}(\omega)}{q_{k}(\omega)} \right ) \leq 1
$$
then by the recursive formula, we have
$$
\Re\left(\frac{q_{k+1}(\omega)}{q_{k}(\omega)} \right )=\Re\left(\omega_{k+1}+\frac{q_{k-1}(\omega)}{q_{k}(\omega)} \right)=\Re (\omega_{k+1})+\Re \left(\frac{q_{k-1}(\omega)}{q_{k}(\omega)} \right ) \geq 1,
$$
using that $\omega_{k}\in \mathbb{N}+\mathbb{Z}i$ for all $k$ and as a result $\Re(\omega_{k+1})\geq 1$. Calling
$$
w_n = \frac{q_{n}(\omega)}{q_{n-1}(\omega)}
$$
and using that $\Re(w_n)\geq 1$ for any $n\geq 1$, we have
$$
K=
\sup_{n\ge1}\sup_{\omega\in E_2^n}
\left(
\frac{|w_n(\omega)+1/2|+1/2}
     {|w_n(\omega)+1/2|-1/2}
\right)^2
\le4.
$$
The digit $e=1$ attains the ratio four, which establishes equality for the full alphabet.

\subsection{Estimating derivatives}

Similarly to the 1D case, our numerical method requires the derivative estimates similar to those in Theorem \ref{thm: 3.1 from Fall_Nussbaum_1D}. To accomplish that we use Remark 4.1 from
\cite{falk2018new}, which gives the following convergence for a nonempty finite
alphabet and the positive eigenfunction normalized by $v_t(0)=1$.
For every multi-index $\alpha$,
\begin{equation}\label{eq:complex derivative formula}
    \frac{D^\alpha v_t(z)}{v_t(z)}=\lim_{n\to \infty} \frac{D^\alpha\left( \sum_{\omega\in E^n}|\theta'_\omega(z)|^t\right)}{\sum_{\omega\in E^n}|\theta'_\omega(z)|^t}
\end{equation}
where the convergence is uniform on $H=[0,1]\times[-1/2,1/2]$.
For a summable countable alphabet the exhaustion argument in
Section \ref{sec: Rd contro frac} gives the same derivative bounds. Using this result,  Theorem  5.8 in \cite{falk2018new} establishes the following estimates for the derivative (here we switch to 2D real number notation)
\begin{theorem}\label{thm: complex derivative estimates}
Let $t>0$ and let $E\subseteq E_2$ be a nonempty finite alphabet.
Then the normalized positive eigenfunction of $F_t$ satisfies
the following estimates for every $(x,y)\in H$:
 $$
  \begin{aligned}
 -2t\le \frac{D_x v_t(x,y)}{v_t(x,y)}&\le 0,\\
    \frac{|D_y v_t(x,y)|}{v_t(x,y)}&\le t,\\
     \frac{|D^2_x v_t(x,y)|}{v_t(x,y)}&\le 2t(2t+1),\\
     -2t\le\frac{D^2_y v_t(x,y)}{v_t(x,y)}&\le \frac{t(2t+1)}{2},\\
     \frac{|D^2_yv_t(x,y)|}{v_t(x,y)}&\le
     B_t:=\max\left\{2t,\frac{t(2t+1)}2\right\}.
     \end{aligned}
$$
\end{theorem}
The last absolute-value bound uses both the lower and upper signed
bounds; the upper signed bound alone is insufficient when $t<3/2$.
The detailed coordinate calculation is given in the proof of
Theorem \ref{thm: complex derivative estimates in Rn}.
We write $A_t=2t(2t+1)$ below.
The first order derivatives, using similar argument as in \eqref{eq: 1d argument using log}
imply that for any two complex numbers $z_1,z_2\in H$, we have
\begin{equation}\label{eq; complex M cone condition}
    v_t(z_1)\le v_t(z_2)e^{\sqrt{5}t|z_1-z_2|}
\end{equation}

\subsection{Numerical method in 2D}

We have several ways of extending the above  1D techniques to 2D, mainly dictated by the choice we partition the rectangular domain $H$ that contains $D_{1/2}$, for example rectangular and triangular partitions, which correspond to tensor and usual Lagrange elements. The tensor elements usually have more degrees of freedom, however, the benefits of simpler data structure, point location, and better approximation properties can easily outweigh slightly larger matrix size. On the other hand triangles are geometrically more flexible which may be important in other examples of conformal iterated function systems, such as Apollonian packing, (see \cite{chousionis2025dimensionspectrum, chousionis2025rigoroushausdorffdimensionestimates}).

\subsubsection{Tensor elements in 2D}

A natural extension of 1D techniques developed in section \ref{sec: numerical falk nussbaum} to 2D situation  is to use tensor elements on rectangles. An arbitrary rectangle $[a_x,b_x]\times [a_y,b_y]$ we can partition in $x$ and $y$ directions as
$$
a_x=x_1<x_2<\cdots<x_{M+1}=b_x\quad \text{and}\quad a_y=y_1<y_2<\cdots<y_{N+1}=b_y.
$$
Thus,
$$
H=[a_x,b_x]\times [a_y,b_y]=\cup_{i=1}^{M}\cup_{j=1}^{N}\tau_{ij}
$$
with
$$
 \tau_{ij}=[x_i,x_{i+1}]\times [y_j,y_{j+1}] .
$$
In the piecewise bilinear case any element from $S^1_{MN}$ is uniquely determined by its  values at the nodes of  $\{(x_i,y_j)\}_{i,j=1}^{M+1,N+1}$ and there is no need to subdivide each element $\tau_{ij}$ any further.  Similarly to the 1D case we will use the standard nodal basis functions in this case  $\{\psi_{i,j}(x,y)\}_{i,j=1}^{M+1,N+1}$ satisfying
$$
\psi_{k,l}(x_i,y_j)=\delta_{k,i}\delta_{l,j}=
\begin{cases}
1\quad k=i,l=j\\
0\quad (k,l)\ne(i,j) \end{cases}
\qquad
$$
for $k,i=1,\ldots,M+1$ and $l,j=1,\ldots,N+1$.
The dimension of the space $S^1_{MN}$ is $(M+1)(N+1)$.

Similarly to 1D case, for any $v\in C(H)$ we can define an interpolant operator $\mathcal{I}_{MN}:C(H)\to S^1_{MN}$ given by
\begin{equation}    \label{eq:2D interpolant}
\mathcal{I}_{MN}v(x,y)= \sum_{i=1}^{M+1}\sum_{j=1}^{N+1}  v(x_i,y_j)\psi_{i,j}(x,y).
\end{equation}
The operator $\mathcal{I}_{MN}$ is linear and, for $v\in C^2(H)$, satisfies the following approximation estimate
\begin{equation}    \label{eq:2D interpolant approximation local}
\begin{aligned}
\|\mathcal{I}_{MN}v-v\|_{L^\infty(\tau_{ij})}&\le \frac{1}{2}\sup_{x\in \tau_{ij}}|(x-x_i)(x_{i+1}-x)| \|D^2_{xx}v\|_{L^\infty(\tau_{ij})}\\
&+\frac{1}{2}\sup_{y\in \tau_{ij}}|(y-y_j)(y_{j+1}-y)| \|D^2_{yy}v\|_{L^\infty(\tau_{ij})}\\
&\le \frac{1}{8}\left(h_{x,i}^2\|D^2_{xx}v\|_{L^\infty(\tau_{ij})}+h_{y,j}^2\|D^2_{yy}v\|_{L^\infty(\tau_{ij})}\right),
\end{aligned}
\end{equation}
where
$$
h_{x,i}= |x_{i+1}-x_i|\quad\text{and}\quad h_{y,j}= |y_{j+1}-y_j|.
$$
Thus if we denote by
$$
h_x=\max_i |h_{x,i}| \quad\text{and}\quad h_y=\max_j |h_{y,j}|
$$
taking the supremum over all intervals, we obtain
\begin{equation}    \label{eq:2D interpolant approximation}
\|\mathcal{I}_{MN}v-v\|_{L^\infty(H)}\le  \frac{1}{8}\left(h_{x}^2\|D^2_{xx}v\|_{L^\infty(H)}+h_{y}^2\|D^2_{yy}v\|_{L^\infty(H)}\right).
\end{equation}

\subsection{Two-sided estimates for 2D continued fraction IFS}
For simplicity, we consider a partition of
$H=[0,1]\times[-1/2,1/2]$ into uniform squares of side length $h$,
i.e.
$$
h_{x,i}=h_{y,j}=h_x=h_y:=h.
$$
For any $(x,y)\in[0,1]\times[-1/2,1/2]$ using \eqref{eq:2D interpolant approximation local} and \eqref{eq; complex M cone condition}, we have
\begin{equation}\label{eq: interpolant estimate 2D}
\begin{aligned}
|v_t-\mathcal I_{MN}v_t|(x,y)
&\le\frac{h^2}{8}\left(
 \sup_{\tau_{ij}}|D^2_{xx}v_t|+
 \sup_{\tau_{ij}}|D^2_{yy}v_t|\right)\\
&\le\frac{h^2}{8}(A_t+B_t)\sup_{\tau_{ij}}v_t\\
&\le\frac{A_t+B_t}{8}h^2e^{\sqrt{10}th}v_t(x,y),
 \qquad (x,y)\in\tau_{ij}.
\end{aligned}
\end{equation}
Here the suprema are over the square containing $(x,y)$, whose
diameter is $\sqrt2h$, and we used
\eqref{eq; complex M cone condition}. Thus, exactly as in the 1D case
 we are able to express the error between interpolant and function at arbitrary point $(x,y)$ in terms of the value of the function at exactly  the same point $(x,y)$, which is important in the following analysis.

Define a constant
$$
C_{t,h}:=\frac{A_t+B_t}{8}h^2e^{\sqrt{10}th}.
$$
Using the definition of $F_t$ and the estimate \eqref{eq: interpolant estimate 2D}, we have
$$
\begin{aligned}
\left|F_t(v_t)-F_t(\mathcal{I}_{MN}v_t)\right|(x,y)&=\left|F_t(v_t-\mathcal{I}_{MN}v_t)(x,y)\right|\\
&\le\sum_{e \in E}\|\theta'_e(x,y)\|^t |v_t-\mathcal{I}_{MN}v_t|(\theta_e(x,y))\\
&\le C_{t,h}\sum_{e \in E} \|\theta'_e(x,y)\|^t v_t(\theta_e(x,y))\\
&= C_{t,h}F_t(v_t)(x,y).
\end{aligned}
$$
Now provided $h$ is so small that $C_{t,h}<1$, the above estimate implies
$$
(1+C_{t,h})^{-1} F_t(\mathcal{I}_{MN}v_t)(x,y)\le F_t(v_t)(x,y)\le(1-C_{t,h})^{-1} F_t(\mathcal{I}_{MN}v_t)(x,y),
$$
which gives us the desired two-sided estimate since $\mathcal{I}_{MN}v_t\in S^1_{MN}$.

The absolute-value estimate gives both sides of the comparison.
In particular,
\[
 (1-C_{t,h})F_tv_t\le F_t\mathcal I_{MN}v_t
 \le(1+C_{t,h})F_tv_t.
\]
For $t\ge3/2$, $B_t=t(2t+1)/2$ and the displayed interpolation
constant reduces to $5t(2t+1)h^2e^{\sqrt{10}th}/16$.
For smaller $t$ the maximum defining $B_t$ must be retained.
The matrix entries are
\[
 (M_t^h)_{(k,l),(i,j)}
 =\sum_{e\in E}|z_{kl}+e|^{-2t}
     \psi_{i,j}(\theta_e(z_{kl})),\qquad z_{kl}=x_k+iy_l.
\]
Their spectral radius is compared with $e^{P_E(t)}$ by
\eqref{eq: matrix spectral certificate} and
\eqref{eq: collatz certificate}.

\subsection{Truncation of infinite alphabet}

To have a practical method, the alphabet needs to be truncated with good tail estimates. Theorems 5.12 and 5.13 in \cite{falk2018new}  provide the following estimates.
\begin{prop}\label{thm: Tail estimates from Falk_Nuss complex}
Let $E=E_2$ and let $v_t$, normalized by $v_t(0)=1$, be the strictly positive
 eigenfunction of $F_t$ in \eqref{eq: Perron_Frobenius_1D}. Assume that
$t > 1$ and $R > 2$. Then for any $z \in H=[0,1]\times[-1/2,1/2]$ we have the following upper estimate,
\[
\begin{aligned}
&\sum_{\substack{|e| > R}} \frac{1}{|z+e|^{2t}} \, v_t\bigl(\theta_e(z)\bigr)\\
&\le
\exp\!\left(\frac{t}{\sqrt{R^2-R}}\right)
\left(\frac{R}{R-1}\right)^t\cdot\left[
\frac{1}{2t-1}\left(\frac{1}{R-1}\right)^{2t-1}
+
\frac{\pi}{2}\frac{1}{t-1}\left(\frac{1}{R-\sqrt{2}}\right)^{2t-2}
\right] v_t(0).
\end{aligned}
\]
and lower estimate,
\[
\sum_{\substack{e\in E_2\\|e|>R}}\frac{v_t(\theta_e(z))}{|z+e|^{2t}}\ge\exp\!\left(-\frac{\sqrt{5}t}{\sqrt{R^2-R}}\right)
\left(\frac{R}{R+\sqrt{5}+5/(4R)}\right)^t
 v_t(0)\sum_{\substack{e\in E_2\\|e|>R}}\frac{1}{|e|^{2t}}.
\]
\end{prop}
Using these estimates, one can obtain a two-sided estimate for the tail. However,
the required cutoff depends on the desired error, and the slowest decaying term in the upper estimate has order $(R-\sqrt2)^{2-2t}$. In Section \ref{sec: truncation rd} we provide truncation estimates for an arbitrary dimension $d$.

\subsection{Case of invariant domain and alphabet under complex conjugation}

Let $\varnothing\ne\mathcal B\subseteq E_2$ be invariant under
complex conjugation, and take $D=H$ or $D=D_{1/2}$.
Let $s\ge0$ satisfy
\[
\sum_{b\in\mathcal B}\|\theta_b'\|_\infty^s<\infty.
\]
Let
\[
\mathcal{B}_0 := \{ b \in \mathcal{B} : \operatorname{Im}(b) = 0 \}, \quad
\mathcal{B}_+ := \{ b \in \mathcal{B} : \operatorname{Im}(b) > 0 \}
\]
and similarly
$$
{D}^+ := \{ z \in D : \operatorname{Im}(z) \geq  0 \}.
$$
For a function on $D^+$, use its even extension to $D$.
Equivalently, define $Q(z)=\Re z+i|\Im z|$ and evaluate the stored
function at $Q(w)$ whenever a branch image is $w$.
Then, for any function \( f : D \to \mathbb{C} \) satisfying \( f(\bar{z}) = f(z) \), define the reduced transfer operator \( \widetilde{\mathcal{L}}_s \) for \( z \in D^+  \) by:

\[
(\widetilde{\mathcal{L}}_s f)(z) :=
\sum_{b \in \mathcal{B}_0} |\theta_b'(z)|^s f(\theta_b(z))
+ \sum_{b \in \mathcal{B}_+} \left[
|\theta_b'(z)|^s f(\theta_b(z)) +
|\theta_b'(\bar{z})|^s f(\theta_b(\bar{z}))
\right].
\]
Uniqueness of the normalized positive eigenfunction implies that
it is invariant under conjugation when the alphabet is symmetric.
Thus this equivalent form reduces the stored domain and the number
of distinct digit orbits. Both terms for a nonreal digit must still
be retained with their distinct weights. This reduction applies only
to alphabets invariant under conjugation; it does not apply after
deleting a single nonreal digit from the full alphabet.
On even functions, the transfer operators for the real branches
$\phi_e$ and the holomorphic branches $\theta_e$ agree, since their
images are conjugates and their weights agree. For symmetric
alphabets their leading eigenvalues therefore agree. No such
identification is made for nonsymmetric subalphabets.

\section{Dimension spectrum in two dimensions}\label{sec: Dimension spectrum 2D}

We consider the holomorphic continued fraction system
\[
 \theta_e(z)=\frac1{z+e},\qquad
 E=\mathbb N+i\mathbb Z,\qquad
 X=\{z\in\mathbb C:|z-1/2|\le1/2\}.
\]
For $A\subseteq E$, write $\mathcal S_A=\{\theta_e:e\in A\}$ and
$h(A)=\dim_H J_A$. All subsystem computations below use these
holomorphic branches, including when $A$ is not invariant under
complex conjugation. We establish
\[
 DS(\mathcal S_E)=[0,h(E)]
\]
by a verified chain of overlapping spectrum intervals, followed by
a separate argument for the interval starting at zero.

\subsection{Ordering and prefixes}
For $e=m+ni$, put
\[
 Q(e)=(2m+1)^2+4n^2.
\]
The branch derivative extrema on $X$ are
\[
 \|\theta'_e\|_\infty=\frac4{(\sqrt{Q(e)}-1)^2},
 \qquad
 \inf_{z\in X}|\theta'_e(z)|=\frac4{(\sqrt{Q(e)}+1)^2}.
\]
We order the digits by increasing $Q$, resolving ties by increasing
$(m,n)$ lexicographically. Throughout this section,
$\{Q\le q\}$ denotes $\{e\in E:Q(e)\le q\}$.
For a finite deleted set $D\subseteq\{Q\le q\}$, define
\[
 A=E\setminus D,\qquad
 F(D,q)=\{Q\le q\}\setminus D,\qquad
 k_0=\#\{Q\le q\}-\#D.
\]
Enumerate $A=\{\alpha_k:k\ge1\}$ in the inherited order. Since the
cutoff ends at a complete $Q$-shell, $F(D,q)$ is exactly the first
$k_0$ surviving digits of $A$.

We apply Lemma~\ref{lem: key spectrum lemma} with the distortion bound
$K=4$. For each row of Table~\ref{tab:cf2d-spectrum-chain}, with endpoints
$a<b$, we verify
\begin{equation}\label{eq:cf2d-prefix-pressure}
 P_{F(D,q)}(a)<0
\end{equation}
and the condition
\begin{equation}\label{eq:cf2d-spectrum-tail}
 4^{2b}\|\theta'_{\alpha_k}\|_\infty^b
 \le\sum_{n>k}\|\theta'_{\alpha_n}\|_\infty^b
 \quad\text{for every }k\ge k_0+1.
\end{equation}
Except in the first row, we also verify $h(A)>b$. The lemma then gives
$[a,b]\subseteq DS(\mathcal S_A)\subseteq DS(\mathcal S_E)$.
For the first row we instead use $h(E)\le2$, obtaining
$[a,h(E)]\subseteq DS(\mathcal S_E)$. Its nonemptiness is established
by the lower pressure certificate in row~2. Each subsequent $b$ is
exactly the preceding $a$, so the intervals have no gaps.
The successive deleted sets need not be nested: every $A$ is a
subalphabet of $E$.

\subsection{Certified pressure comparisons and the chain}
All pressure calculations use the full rectangle
$H=[0,1]\times[-1/2,1/2]$, partitioned into squares of side $h=1/64$.
The absolute-value interpolation constant is
\[
 A_t=2t(2t+1),\qquad
 B_t=\max\left\{2t,\frac{t(2t+1)}2\right\},\qquad
 C_{t,h}=\frac{A_t+B_t}{8}h^2e^{\sqrt{10}th}<1.
\]
The maximum defining $B_t$ is retained, since some exponents in the
chain are below $3/2$. For a finite prefix $F$, let $M_F(t)$ be its
bilinear collocation matrix and put
\[
 U_F(t)=\frac{M_F(t)}{1-C_{t,h}}.
\]
For the cofinite alphabet $A=E\setminus D$, let $M_{A,R}(t)$ retain
exactly the digits in $A$ with $|e|<R$. We use $R=32$, so every deleted
digit lies inside the retained portion, and put
\[
 L_{A,R}(t)=\frac{M_{A,R}(t)}{1+C_{t,h}}
             +C_{R,l}(t)\mathbf1b_0^{\mathsf T},
\]
where $b_0$ selects the node at zero. To specify the tail coefficient,
use $L_m,U_m$ from Lemma~\ref{lem: application to e-2t} with $m=1,2$ and set
\[
 S_l(R,t)=\max\left\{0,\frac{L_2(R,2t)-U_1(R,2t)}2\right\}.
\]
For $t>1$ and $R>\sqrt2$, the coefficient used here is
\[
 C_{R,l}(t)=
 \exp\left(-\frac{\sqrt5t}{R-\sqrt5/2}\right)
 \left(1+\frac{\sqrt5}{2R}\right)^{-2t}S_l(R,t).
\]
Indeed, $|z|\le\sqrt5/2$ on $H$, and for $|e|\ge R$ we have
$|\theta_e(z)|\le(R-\sqrt5/2)^{-1}$ and
$|z+e|\le|e|(1+\sqrt5/(2R))$. Combining these inequalities with
\eqref{eq; complex M cone condition} and the lower lattice-sum bound
proves the stated tail comparison for the eigenfunction of the
cofinite system. Thus the rank-one term is added after interpolation
division, and no symmetry assumption is required.

For the positive nodal witnesses $w^+,w^-$, the verified bounds are
\[
 \max_i\frac{(U_F(a)w^+)_i}{w^+_i}\le\eta^+<1,
 \qquad
 \min_i\frac{(L_{A,R}(b)w^-)_i}{w^-_i}\ge\eta^->1.
\]
The spectral-radius comparisons therefore prove
\eqref{eq:cf2d-prefix-pressure} and $h(A)>b$, respectively.
The first row requires only the upper pressure test.

For compact notation in the tables, let
\[
 \mathcal B=\{1\pm i\},\qquad
 \mathcal C=\{1\pm2i\},\qquad
 \mathcal D=\{2\pm i\},\qquad
 \mathcal G=\{2\pm2i\}.
\]
\begin{table}[ht]
\centering\small
\begin{tabular}{r l r r r r}
\hline
$j$ & $D_j$ & $b_j$ & $a_j$ & $q_j$ & $k_{0,j}$\\
\hline
1 & $\varnothing$ & 2.000000 & 1.837954 & 709 & 254 \\
2 & $\varnothing$ & 1.837954 & 1.823789 & 389 & 135 \\
3 & $\{1-2i\}$ & 1.823789 & 1.796238 & 377 & 132 \\
4 & $\{2\}\cup\mathcal D$ & 1.796238 & 1.757280 & 337 & 113 \\
5 & $\{2\}\cup\mathcal C\cup\mathcal G$ & 1.757280 & 1.703661 & 289 & 93 \\
6 & $\{2\}\cup\mathcal B$ & 1.703661 & 1.621053 & 233 & 76 \\
7 & $\{Q\le41\}\setminus\{1,2\}$ & 1.621053 & 1.458101 & 169 & 46 \\
8 & $\{Q\le41\}$ & 1.458101 & 1.232000 & 85 & 16 \\
\hline
\end{tabular}
\caption{Verified spectrum chain for the holomorphic continued fraction system.
All endpoints are exact terminating decimals. The first row uses the
ambient bound $b_1=2$.}
\label{tab:cf2d-spectrum-chain}
\end{table}

\begin{table}[ht]
\centering\small
\begin{tabular}{r r r}
\hline
$j$ & $\eta^+$ & $\eta^-$\\
\hline
1 & 0.99652788 & -- \\
2 & 0.99660980 & 1.03250101 \\
3 & 0.99659729 & 1.01527688 \\
4 & 0.99657520 & 1.01450258 \\
5 & 0.99660779 & 1.02445056 \\
6 & 0.99650833 & 1.01205345 \\
7 & 0.99647814 & 1.03765169 \\
8 & 0.62265723 & 1.16051820 \\
\hline
\end{tabular}
\caption{Verified pressure-ratio bounds. Upper bounds are rounded upwards
and lower bounds downwards. Every test uses $N=64$, and the cofinite
lower comparisons retain $|e|<32$. All $65^2$ nodes are checked for
each sign; no symmetry reduction is used.}
\label{tab:cf2d-spectrum-ratios}
\end{table}

\subsection{Verification at all subsequent indices}
The norm-tail condition \eqref{eq:cf2d-spectrum-tail} is distinct from
the transfer-operator truncation estimate. Let
\[
 c_Q=\#\{e\in E:Q(e)=Q\},\qquad
 w_b(Q)=\left(\frac4{(\sqrt Q-1)^2}\right)^b.
\]
Since all deleted digits precede the cutoff, it suffices to verify
\begin{equation}\label{eq:cf2d-shell-condition}
 4^{2b}w_b(Q)\le\sum_{Q'>Q}c_{Q'}w_b(Q')
 \quad\text{for every realized shell }Q>q.
\end{equation}
This tests the last member of each tied shell, where the remaining
sum is smallest. The initial shells $(Q,c_Q)$ are
$(9,1),(13,2),(25,3),(29,2),(41,2)$.

We use exact integer counts for every shell $Q\le4L^2$, with $L=128$.
For each such reference shell above $q$, the finite suffix sum is
supplemented by the rigorous omitted-tail lower bound $S_l(L+1/2,b)$.
This is valid because every digit with $|e|\ge L+1/2$ has $Q(e)>4L^2$
and $\|\theta'_e\|_\infty^b\ge|e|^{-2b}$.
Arb arithmetic verifies all these finite tests.

For the infinite completion put $p=2b>2$ and
\[
 a_L(b)=\frac12\left[
 \frac{2\pi}{p-2}(1+\sqrt2/L)^{-p}
 -\frac{2}{(p-1)L}(1-1/L)^{-p}\right].
\]
The lattice-sum estimates imply
$S_l(r,b)\ge a_L(b)r^{2-p}$ for $r\ge L$.
If $r=\sqrt Q/2$, every digit $f$ with $|f|\ge r$ is later in the
$Q$ order and contributes at least $|f|^{-p}$. Moreover,
\[
 4^{2b}w_b(Q)
 =4^{2b}(r-1/2)^{-p}
 \le4^{2b}r^{-p}(1-1/(2L))^{-p}.
\]
Consequently it is sufficient to check
\[
 \frac{a_L(b)L^2(1-1/(2L))^p}{4^{2b}}>1.
\]
Arb verifies this inequality for every exponent in the chain.
Together with the finite shell tests, it proves
\eqref{eq:cf2d-shell-condition} at every later index.

\subsection{The terminal interval and full spectrum}
Let
\[
 A_*=E\setminus\{Q\le41\}.
\]
Exactly ten digits are deleted. At $\tau=1.232$, the preceding
finite-plus-infinite verification proves the required norm-tail
inequality beyond $Q=41$. To establish $h(A_*)>\tau$, consider
\[
 B_* = \{e\in E:41<Q(e)\le400\}\subset A_*.
\]
This finite subsystem contains 127 digits, and an interval evaluation gives
\[
 \sum_{e\in B_*}\inf_{z\in X}|\theta'_e(z)|^{\tau}
 =\sum_{e\in B_*}\left(\frac4{(\sqrt{Q(e)}+1)^2}\right)^{1.232}
 >1.12476766>1.
\]
Hence the finite transfer operator has spectral radius greater than
one, and $h(A_*)\ge h(B_*)>1.232$.
The initial one-map subsystem of $A_*$ has pressure zero at exponent
zero. Applying Lemma~\ref{lem: key spectrum lemma} with
$k_0=1$, $t_1=0$, and $t_2=1.232$ therefore yields
\[
 [0,1.232]\subseteq DS(\mathcal S_{A_*})\subseteq DS(\mathcal S_E).
\]
The last row of Table~\ref{tab:cf2d-spectrum-chain} reaches $a_8=1.232$.
Combining the terminal interval with the chain gives
$[0,h(E)]\subseteq DS(\mathcal S_E)$; the reverse inclusion follows
from monotonicity under alphabet inclusion. Thus
\[
 \boxed{DS(\mathcal S_E)=[0,h(E)].}
\]

The certificates use exact rational grid geometry, 128-bit Arb bounds
for scalar powers and constants, and explicit binary64 rounding-error
bounds for positive sums. Floating eigenvectors are frozen strictly
positive witnesses; their eigenvector accuracy is not assumed in the
verification. A separate replay script reconstructs every alphabet and
recomputes all pressure inequalities, infinite-tail checks, and endpoint
overlaps from the stored witnesses. The verification scripts, witnesses,
and certificate reports accompany this computation. The certificates
reported here were computed and replayed in Python.

\section{Continued fraction IFS in $\mathbb{R}^d$}\label{sec: Rd contro frac}

In 2D,  we could conveniently  use complex numbers and represent the M\"obius transformations by $2\times 2$ matrices with complex entries. In higher dimensions, there are several possible attractive choices. For example, one can increase the size of the matrices and keep scalar coefficients, real or complex, or  enlarge the class of numbers, but
to keep the $2\times 2$ matrix size. In our presentation, we will follow the second choice.
To obtain the convenient expressions for the composition of the maps, we will use Clifford algebras; the paravectors of $C_{d-1}$ represent $\mathbb R^d$. In the description below  we will follow  \cite{beardon2003continued, waterman1993mobius}, which illustrate how to represent the M\"obius transformations by $2\times 2$ matrices with entries from the Clifford algebra.

\subsection{Basic properties of Clifford numbers}\label{sec: Clifford}
We  consider the Clifford algebra $C_d$, $d\geq 1$, which is the real associative algebra generated by $d$ elements
$$
i_1,\dots,i_d
$$
subject to the relations
$$
i_k^2=-1,\ k=1,\dots,d\quad\text{and}\quad i_ki_l=-i_li_k,\quad  k,l=1,\dots,d,\ l\neq k.
$$
It is also convenient to introduce an element $i_0 =1$.

Every element of $C_d$ can be expressed uniquely in the form
$$
a = \sum a_II
$$
where the sum is over all products
$$
I = i_{v_1}i_{v_2}\dots i_{v_k}\quad \text{with}\quad 1\le v_1<v_2<\cdots<v_k\le d,\quad \text{and}\quad a_I\in \mathbb{R}.
$$
Here we use the convention that the empty
product is  identified with the real number $1$.

It is easy to see that $C_d$ is  a real vector space of dimension $2^d$. One can identify
$C_0$ with $\mathbb{R}$, $C_1$ with $\mathbb{C}$, and $C_2$ with the quaternions, $\mathbb{H}$.  For
$d\geq 3$ one has to be careful since $C_d$ contains zero divisors, for example, $(i_1+i_2i_3)(i_1-i_2i_3)=0$.
We will equip $C_d$ with the
Euclidean norm so that if $a = \sum a_II$ , then $|a|^2 =\sum a_I^2$. Similarly to the  complex
numbers, we distinguish the real and "imaginary" parts:
$$
a= a_{\mathbb{R}}+ a_\mathbb{C}:=a_0+a_\mathbb{C}\quad \text{hence}\quad |a|^2= a^2_{\mathbb{R}}+ |a_\mathbb{C}|^2.
$$
There are three involutions of $C_d$:
\begin{enumerate}
    \item $^*$: replaces each $I = i_{v_1}i_{v_2}\dots i_{v_k}$ with  $i_{v_k}\dots i_{v_2}i_{v_1}$. It determines an anti-automorphism of $C_d$: $(ab)^*=b^*a^*$, $(a+b)^*=a^* + b^*$.
\item $'$: replaces each $i_k$ with $-i_k$ for  $k=1,\cdots,d$. It determines an
automorphism of $C_d$: $(ab)'=a'b'$, $(a+b)'=a' + b'$.
\item $\bar{}$: $\bar{a}=(a')^*=(a^*)'$. This again gives an anti-automorphism of $C_d$.
\end{enumerate}
\begin{exmp}
In $\mathbb{R}^3$ we only need to consider $C_2$, which can be identified with quaternions $\mathbb{H}$.
Any $w\in {C}_2$  can be written in the form
$$
w=w_01+w_1i_1+w_2i_2+w_3i_1i_2,\quad \text{where}\quad w_0,w_1,w_2,w_3\in \mathbb{R}.
$$
Thus, the  "real" part of $w$ is $w_0$ and the "imaginary" part is
$w_1i_1+w_2i_2+w_3i_1i_2$. The three involutions of $w$  are:
\begin{enumerate}
\item  $w^*=w_01+w_1i_1+w_2i_2-w_3i_1i_2$.
\item  $w'=w_01-w_1i_1-w_2i_2+w_3i_1i_2$.
\item $\bar{w}=w_01-w_1i_1-w_2i_2-w_3i_1i_2$.
\end{enumerate}
\end{exmp}
In $C_d$, there are two important classes of elements. Clifford numbers
of the form
$$
x= x_0+x_1i_1+\dots +x_di_d,
$$
we call vectors  and
denote the subspace of these elements by $V_d$, which we identify with $\mathbb{R}^{d+1}$. We
adjoin $\infty$ to $V_d$ to form $\bar{V}_d$ ( following the notation of \cite{ahlfors1986mobius}), so that $\bar{V}_d$ is
identified with $\mathbb{R}^{d+1}_\infty$
. All three involutions map $V_d$ into itself and fix a point at $\infty$.
For Clifford vectors we also have,
$$
x^*=x,  \bar{x}=x'\quad \text{and as a result}\quad  x\bar{x} = \bar{x}x=|x|^2.
$$
The last expression shows that non-zero vectors are
invertible with $x^{-1}=\frac{\bar{x}}{|x|^2}$  and the products of non-zero vectors are
invertible and form a multiplicative group, denoted by $\Gamma_d$. Thus,
$$
\begin{aligned}
\Gamma_0&=\mathbb{R}\backslash \{0\}\quad (\text{real non-zero numbers}),\\
\Gamma_1&=\mathbb{C}\backslash \{0\} \quad (\text{complex non-zero numbers}),\\
\Gamma_2&=\mathbb{H}\backslash \{0\} \quad (\text{quaternion non-zero numbers}).
\end{aligned}
$$
In \cite{ahlfors1986mobius}, Lars Ahlfors proved that if $a, b \in \Gamma_d$, then
$|ab| = |a| \cdot |b|$
and
$|a|^2= a\bar{a} =\bar{a}a$. This is not true for general elements of $C_d$
\begin{exmp}[\cite{waterman1993mobius},p.~88]\quad
\begin{itemize}
    \item Let $a=1+i_1i_2i_3$ then $\bar{a}=a$ so that $\bar{a}a=a\bar{a}=2a\ne2=|a|^2$
    \item For $d\ge4$, put $b=i_4a$. Then $ab=ai_4a=0$ but $ba=i_4a^2\ne0$, so $|ab|\ne|ba|$ in general.
\end{itemize}
\end{exmp}
One should be careful since  the groups $\Gamma_d$ for $d\geq 2$ are not commutative.
The following result is shown in \cite[Thm.~1]{waterman1993mobius}, which is important for our presentation
\begin{prop}
If $x,y\in C_d$, then
\begin{enumerate}
    \item
    $$
    x\cdot y = (x\bar{y})_{\mathbb{R}}=(\bar{x}y)_{\mathbb{R}}=\sum_{i=0}^{2^d-1} x_iy_i
    $$
    \item
    $$
    |x|^2 = (x\bar{x})_{\mathbb{R}}=(\bar{x}x)_{\mathbb{R}}=\sum_{i=0}^{2^d-1} x_i^2
    $$
    \item
    $$
    |xy|=|x|\cdot |y|\quad \text{if}\quad x\in \Gamma_d\quad \text{or}\quad y\in \Gamma_d.
    $$
\end{enumerate}
\end{prop}
\subsection{M\"obius transformation in $\mathbb{R}^d$}

\begin{defn}
A $2\times 2$ matrix $\left(\begin{array}{cc}
    a & b \\
    c & d
\end{array}\right)$
is called a Clifford (Vahlen) matrix if:
\begin{enumerate}
    \item
    $a,b,c,d\in \Gamma_d\cup\{0\}$
    \item
    $ad^*-bc^*=\pm1$
    \item
    $ab^*$, $cd^*$, $c^*a$, and $d^*b$ belong to the paravector space $V_d$.
\end{enumerate}
\end{defn}

The key result that allows us to extend the theory of  M\"obius transformations to $\mathbb{R}^d$ very similar to the complex number case is the following theorem.
\begin{thm}[Vahlen and Maass]
    The Clifford matrices form a group $\operatorname{Vah}_{\pm}(\Gamma_d)$. Each  element $g=\left(\begin{array}{cc}
    a & b \\
    c & d
\end{array}\right)\in \operatorname{Vah}_{\pm}(\Gamma_{d})$
induces a well-defined mapping $\mathbb{R}^{d+1}\cup\{\infty\}\to \mathbb{R}^{d+1}\cup\{\infty\} $ given by
$$
x\to g(x) = (ax+b)(cx+d)^{-1}
$$
with matrix multiplication corresponding to composition of mappings. Moreover,
$$
\|Dg(x)\|=\frac{|\Delta|}{|cx+d|^2},
$$
where $\Delta$ is the pseudo-determinant given by
$$
\Delta = ad^*-bc^*.
$$
\end{thm}

\subsection{Application to continued fractions in $\mathbb{R}^d$}

For $\mathbb R^d$ we use $C_{d-1}$, whose paravector space has
$d$ real coordinates. The Clifford inverse maps are given by
\cite{beardon2003continued}
$$
\Phi_e=\left(\begin{array}{cc}
    0 & 1 \\
    1 & e
\end{array}\right): x\mapsto (x+e)^{-1}
$$
where $x$ and $e$ are paravectors and the first real coordinate of $e$ is at least one, i.e.
$$
x=x_0+x_1i_1+\cdots + x_{d-1}i_{d-1}\quad \text{and}\quad e=e_0+e_1i_1+\cdots + e_{d-1}i_{d-1}.
$$
Thus, since for any nonzero paravector $e\in V_{d-1}$
$$
\theta_e({x})=\frac{\bar{{x}}+\bar{e}}{|{x}+e|^2}=(x+e)^{-1},
$$
it has the matrix representation
$$
\Phi_e=\left(\begin{array}{cc}
    0 & 1 \\
    1 & e
\end{array}\right).
$$
It is easy to check that for a Clifford vector $e=e_0+e_1i_1+\cdots + e_{d-1}i_{d-1}$, all conditions for a Vahlen matrix are satisfied and for any number of vectors $\omega_1,\omega_2,\dots,\omega_m$, with the notation $\omega=(\omega_1,\omega_2,\dots,\omega_m)$, we can define a composition of maps
$$
\theta_\omega({x})=\left(\theta_{\omega_1}\circ\theta_{\omega_2}\circ\cdots\circ\theta_{\omega_m}\right)(x)
$$
by considering the matrix multiplication
$$
\Phi_1\Phi_2\cdots\Phi_m,\quad \text{where}\quad \Phi_j=\left(\begin{array}{cc}
    0 & 1 \\
    1 & \omega_j
\end{array}\right).
$$
By induction, it is straightforward to check that
\begin{equation}\label{eq: composition maps in Rn}
\Phi_1\Phi_2\cdots\Phi_m=\left(\begin{array}{cc}
    A_{m-1} & A_{m} \\
    B_{m-1} & B_m
\end{array}\right),
\end{equation}
where
$$
A_0 = 0,\quad A_1 = 1,\quad B_0 = 1,\quad B_1 = \omega_1,
$$
and $A_k$ and $B_k$ are given recursively,
\begin{equation}\label{eq: induction formulas for Ak and Bk}
A_{k+1} = A_{k-1} + A_k \omega_{k+1},\quad  B_{k+1} = B_{k-1} + B_k \omega_{k+1}.
\end{equation}

We now return to Euclidean coordinates
$x=(x_1,\ldots,x_d)$, with $x_1$ corresponding to the scalar
component of the paravector representation.
The original real maps in \eqref{def:phi_e} satisfy
$\phi_e=J\circ\theta_e$, where
$J(x_1,x_2,\ldots,x_d)=(x_1,-x_2,\ldots,-x_d)$.
Consequently the displayed matrix formulas apply to $\theta_e$.
For the real family we also need the following word formula.

\begin{lem}\label{lem: real normal form}
For a real word $\omega=(\omega_1,\ldots,\omega_m)$, set
\[
 w_1=\omega_1,\quad c_1=1,\qquad
 w_{k+1}=\omega_{k+1}+\frac{w_k}{|w_k|^2},\quad
 c_{k+1}=c_k|w_k|^2.
\]
Then $(w_k)_1\ge1$, $c_k>0$, and
\begin{equation}\label{eq: real word derivative}
 \|D\phi_\omega(x)\|=c_m^{-1}|x+w_m|^{-2},\qquad x\in H.
\end{equation}
\end{lem}
\begin{proof}
Write $I(y)=y/|y|^2$. The identity
\[
 |y|^2|I(y)+w|^2=|w|^2|y+I(w)|^2
\]
and the chain rule prove the formula by induction when a digit
is appended on the right of a word. The first coordinate of $I(w)$
is positive whenever the first coordinate of $w$ is positive,
so $(w_k)_1\ge1$ follows by the same induction.
For the auxiliary family $\theta_e$, the corresponding recurrence
is $w_{k+1}=\omega_{k+1}+w_k^{-1}$.
\end{proof}
To use Lemma \ref{lem: key spectrum lemma} for establishing the dimension spectrum, we require essentially two key results: (sharp) estimate for best distortion constant $K$ and the derivatives of the leading eigenfunctions of the Perron-Frobenius operator $F_t$. The analyses of these two results are related and use \eqref{eq: composition maps in Rn} for the auxiliary family and \eqref{eq: real word derivative} for the real family. To estimate derivatives, we use  Remark 4.1 from
\cite{falk2018new}, which states that for any $x\in H:= [0,1]\times [-1/2,1/2]^{d-1}$, for a nonempty finite alphabet and the positive eigenfunction
$v_t$ normalized by $v_t(0)=1$, every multi-index $\alpha$ satisfies
\begin{equation}\label{eq: derivative limit Rd}
    \frac{D^\alpha v_t(x)}{v_t(x)}=\lim_{m\to \infty} \frac{D^\alpha\left( \sum_{\omega\in E^m}|\phi'_\omega(x)|^t\right)}{\sum_{\omega\in E^m}|\phi'_\omega(x)|^t}
\end{equation}
where the convergence is uniform in $x$.
The smooth positive-eigenfunction theorem applies because the
weights and maps are smooth on a neighborhood of $H$ and the
two-letter compositions are uniformly contracting. The expression
for $F_t^m\mathbf1$ is the sum over all words, with reversal of
their enumeration if needed. A summable countable alphabet is
treated by finite exhaustion below. Our goal is to establish that for any $\mathbb{R}^d$ the best distortion constant  $K=4$  and the first and second order derivatives satisfy estimates analogous  to
Theorem \ref{thm: complex derivative estimates}.

\subsection{Best distortion constant estimate}
From \eqref{eq: composition maps in Rn}, we obtain
\begin{equation}\label{eq: mobius composition in Rn}
\theta_\omega({x})=\left(\theta_{\omega_1}\circ\theta_{\omega_2}\circ\cdots\circ\theta_{\omega_m}\right)(x)=(A_{m-1}x+A_{m})(B_{m-1}x+B_m)^{-1}
\end{equation}
and
\begin{equation}\label{eq: clifford word derivative}
|\theta'_\omega({x})|=|B_{m-1}x+B_m|^{-2}= |B_{m-1}|^{-2}|x+B_{m-1}^{-1}B_m|^{-2},
\end{equation}
since $|\Delta|=1$. Using the expressions \eqref{eq: mobius composition in Rn} and \eqref{eq: clifford word derivative}, we can establish that as in 1D and 2D
\begin{lem}\label{lem: Best distorion in Rn}
For the full alphabet $E=E_d$, the best distortion constant of
either the real or the auxiliary family is four. For every
subalphabet, four is a valid uniform distortion bound. In particular,
   $$
K:=\sup_{m\in \mathbb{N}}\sup_{\omega\in E^m}\frac{\sup_{x\in X} |\theta'_\omega(x)|}{\inf_{x\in X} |\theta'_\omega(x)|}=4.
$$
\end{lem}
\begin{proof}
We start with \eqref{eq: clifford word derivative}. As in the
complex case, we prove simultaneously that each
$B_{k-1}^{-1}B_k$ is a paravector and its real part is at least one.
For the induction step,
$$
\Re\left(B_{k-1}^{-1}B_k \right ) \geq 1\quad \text{then}\quad \Re\left(B_{k}^{-1}B_{k+1} \right ) \geq 1.
$$
Obviously for $k=1$,
$$
\Re\left(B_{0}^{-1}B_1 \right )=\Re\left(\omega_1 \right )\geq 1,
$$
since $\omega_1\in \mathbb{N}\times\mathbb Z^{d-1}$.
For $k\geq 1$ using the recursive formulas \eqref{eq: induction formulas for Ak and Bk}, we have
$$
B_{k}^{-1}B_{k+1}=B_{k}^{-1}\left(B_{k-1} + B_k \omega_{k+1}\right)=
B_{k}^{-1}B_{k-1} + \omega_{k+1}.
$$
Since by induction $B_{k-1}^{-1}B_k$ is a paravector with
$\Re\left(B_{k-1}^{-1}B_k\right)\ge1$ and $B_{k}^{-1}B_{k-1}=(B_{k-1}^{-1}B_k)^{-1}$, it follows that
$$
\Re\left(B_{k}^{-1}B_{k-1}\right)>0
$$
and as a result
$$
\Re\left(B_{k}^{-1}B_{k-1} + \omega_{k+1}\right)>\Re\left(\omega_{k+1}\right)\geq 1
$$
since $\omega_{k+1}\in \mathbb{N}\times\mathbb Z^{d-1}$.
 Calling
$$
w_m = B_{m-1}^{-1}B_m.
$$
Notice that the above induction argument also shows that $w_m$ is a paravector, since $B_{0}^{-1}B_1 =\omega_1$ is one. As a result $|x+w_m|$ is actually a Euclidean norm in $\mathbb R^d$. Finally, using
 that $\Re(w_m)\geq 1$ for any $m\geq 1$, we have
  $$
\frac{\sup_{x\in X} |\theta'_\omega(x)|}{\inf_{x\in X} |\theta'_\omega(x)|}=\frac{(|w_m+1/2|+1/2)^2}{(|w_m+1/2|-1/2)^2}
$$
and
$$
K:=\sup_{m\in\mathbb N}\sup_{\omega\in E^m}
\frac{(|w_m(\omega)+1/2|+1/2)^2}
     {(|w_m(\omega)+1/2|-1/2)^2}
\le4.
$$
The digit $(1,0,\ldots,0)$ attains the ratio four, so the
full-alphabet constant is exactly four.

For the real maps, Lemma \ref{lem: real normal form} gives
\begin{equation}\label{eq: mobius composition derivative in Rn}
 \|D\phi_\omega(x)\|=c_m^{-1}|x+w_m|^{-2},\qquad (w_m)_1\ge1.
\end{equation}
The factor $c_m^{-1}$ cancels in the distortion ratio. Repeating
the same ball calculation gives
\[
 \frac{\sup_X\|D\phi_\omega\|}{\inf_X\|D\phi_\omega\|}
 =\left(\frac{|w_m+v_{1/2}|+1/2}{|w_m+v_{1/2}|-1/2}\right)^2\le4.
\]
Again the digit $(1,0,\ldots,0)$ gives equality. This proves the
assertion for the original real system as well.
\end{proof}

\subsection{First and second derivative estimates}
Similarly to the 1D and 2D cases we have the following estimates.
\begin{theorem}\label{thm: complex derivative estimates in Rn}
Assume that $E\subseteq E_d$ is a nonempty finite alphabet
and $t>0$.
For the positive eigenfunction $v_t$ of $F_t$, normalized by
$v_t(0)=1$, and every $x\in H$, we have
\begin{subequations}
\begin{equation}\label{eq: derivative estimate Rn x1}
 -2t\le\frac{D_{x_1}v_t(x)}{v_t(x)}\le0,
\end{equation}
\begin{equation}\label{eq: derivative estimate Rn xj}
 \frac{|D_{x_j}v_t(x)|}{v_t(x)}\le t,\qquad j=2,\ldots,d,
\end{equation}
\begin{equation}\label{eq: derivative estimate Rn x1x1}
 \frac{|D^2_{x_1x_1}v_t(x)|}{v_t(x)}\le A_t:=2t(2t+1),
\end{equation}
\begin{equation}\label{eq: derivative estimate Rn xjxj}
 \begin{split}
 -2t\le\frac{D^2_{x_jx_j}v_t(x)}{v_t(x)}
 &\le\frac{t(2t+1)}2,\\
 \frac{|D^2_{x_jx_j}v_t(x)|}{v_t(x)}
 &\le B_t:=\max\left\{2t,\frac{t(2t+1)}2\right\},
 \qquad j=2,\ldots,d.
 \end{split}
\end{equation}
\end{subequations}
The same assertions hold for the auxiliary family $\theta_e$.
They also hold for a countable alphabet whenever
$\sum_{e\in E}\|D\phi_e\|_\infty^t<\infty$.
\end{theorem}
\begin{proof}
The proof uses \eqref{eq: derivative limit Rd}. For $m\ge1$, define
\[
 S_m(x)=\sum_{\omega\in E^m}\|D\phi_\omega(x)\|^t.
\]
Then
\begin{equation}\label{eq: convex combination}
 \frac{D^\alpha S_m(x)}{S_m(x)}
 =\frac{\sum_{\omega\in E^m}
              D^\alpha(\|D\phi_\omega(x)\|^t)}{S_m(x)}=\sum_{\omega\in E^m}
       \frac{\|D\phi_\omega(x)\|^t}{S_m(x)}
       \frac{D^\alpha(\|D\phi_\omega(x)\|^t)}
            {\|D\phi_\omega(x)\|^t}.
\end{equation}
Since
\[
 0\le\frac{\|D\phi_\omega(x)\|^t}{S_m(x)}\le1,
 \qquad
 \sum_{\omega\in E^m}\frac{\|D\phi_\omega(x)\|^t}{S_m(x)}=1,
\]
the last expression is a convex combination of the derivative
ratios of the individual word weights. It is therefore sufficient
to estimate these ratios uniformly in the word.

By \eqref{eq: mobius composition derivative in Rn}, the factor
$c_m^{-t}$ cancels in each derivative ratio. Thus we differentiate
\[
 g_\omega(x)=|x+w_m|^{-2t},\qquad (w_m)_1\ge1.
\]
Write $x=x_R+x_I$ and $w_m=\gamma_\omega+\delta_\omega$, where
$x_R=x_1$ and $\gamma_\omega=(w_m)_1\ge1$ are real coordinates
and $x_I,\delta_\omega\in\mathbb R^{d-1}$ are the transverse vectors.
Set
\[
 a=x_R+\gamma_\omega\ge1,\qquad
 b=x_I+\delta_\omega,\qquad Q=a^2+|b|^2.
\]
Then $g_\omega=Q^{-t}$ and
\[
 \frac{\partial g_\omega}{\partial x_R}
 =-2taQ^{-t-1}.
\]
Consequently
\begin{equation}\label{eq: first derivative real}
 \frac{D_{x_1}g_\omega}{g_\omega}=-\frac{2ta}{a^2+|b|^2}.
\end{equation}
As $a\ge1$, we obtain
\[
 -2t\le-\frac{2ta}{a^2+|b|^2}\le0.
\]
The convex-combination formula therefore gives
\[
 -2t\le\frac{D_{x_1}S_m(x)}{S_m(x)}\le0
\]
uniformly in $m$. Passing to the limit proves
\eqref{eq: derivative estimate Rn x1}.

For a fixed transverse coordinate $j\ge2$, put
$u_j=x_j+(w_m)_j$. Then
\begin{equation}\label{eq: first derivative imag}
 D_{x_j}g_\omega=-2tu_jQ^{-t-1},\qquad
 \frac{D_{x_j}g_\omega}{g_\omega}=-\frac{2tu_j}{Q}.
\end{equation}
Since $Q\ge1+u_j^2$,
\[
 \frac{|u_j|}{Q}\le\frac{|u_j|}{1+u_j^2}\le\frac12.
\]
Again by convex combinations,
\[
 \frac{\sum_{\omega\in E^m}|D_{x_j}(\|D\phi_\omega\|^t)|}
 {S_m(x)}\le t.
\]
Passing to the derivative limit proves
\eqref{eq: derivative estimate Rn xj}.

Next we show the second-order derivative estimates.
Differentiating \eqref{eq: first derivative real} gives
\begin{equation}\label{eq: second derivative real}
 \frac{D^2_{x_1x_1}g_\omega}{g_\omega}
 =\frac{4t(t+1)a^2}{Q^2}-\frac{2t}{Q}=2t\frac{(2t+1)a^2-|b|^2}{(a^2+|b|^2)^2}.
\end{equation}
The first expression is at least $-2t/Q\ge-2t$.
For the upper bound, discard the negative term in the numerator
of the second expression and use $Q\ge a^2\ge1$ to obtain
\[
 \frac{D^2_{x_1x_1}g_\omega}{g_\omega}
 \le\frac{2t(2t+1)a^2}{Q^2}\le2t(2t+1).
\]
Since $2t(2t+1)\ge2t$, both signed bounds imply
\[
 \frac{|D^2_{x_1x_1}g_\omega|}{g_\omega}\le2t(2t+1).
\]
Applying \eqref{eq: convex combination} and taking the limit proves
\eqref{eq: derivative estimate Rn x1x1}.

For a transverse coordinate let $a_j^2=Q-u_j^2\ge a^2\ge1$.
Differentiating \eqref{eq: first derivative imag} gives
\begin{equation}\label{eq: second derivative imag}
\begin{aligned}
 \frac{D^2_{x_jx_j}g_\omega}{g_\omega}
 &=\frac{4t(t+1)u_j^2}{Q^2}-\frac{2t}{Q}\\
 &=2t\frac{(2t+1)u_j^2-a_j^2}{(u_j^2+a_j^2)^2}\\
 &\le2t(2t+1)\frac{u_j^2}{(u_j^2+a_j^2)^2}
 \le\frac{t(2t+1)}2.
\end{aligned}
\end{equation}
Here
$u_j^2/(u_j^2+a_j^2)^2\le1/(4a_j^2)\le1/4$.
The first expression also gives the lower bound $-2t$.
It is necessary to retain this lower bound when taking absolute
values: for $t<3/2$ it has larger magnitude than the upper bound.
Thus
\[
 \frac{|D^2_{x_jx_j}g_\omega|}{g_\omega}\le B_t.
\]
Convex combinations and the derivative limit now prove
\eqref{eq: derivative estimate Rn xjxj}.
For the auxiliary maps the same calculation applies to their
denominator $|x+B_{m-1}^{-1}B_m|^{-2t}$, so all estimates remain valid.

Finally consider a summable countable alphabet and exhaust it by nonempty finite alphabets $E_n$. Normalize the eigenfunctions $v_{t,n}$ by $v_{t,n}(0)=1$. The first-order estimates and the segment argument of Corollary \ref{cor: comparing values} give uniform upper and positive lower bounds on $H$. Differentiating $|x+w|^{-2t}$ to any fixed order gives uniform derivative-ratio bounds independent of the alphabet, since $x_1+w_1\ge1$. The finite-alphabet eigenfunctions therefore have uniform bounds in every fixed $C^k(H)$ norm. Arzel\`a--Ascoli and a diagonal subsequence give convergence in each fixed $C^k$ norm. Summability gives convergence of the operators in uniform operator norm, and finite approximation of pressure gives convergence of their eigenvalues to $e^{P_E(t)}$. The limit is a strictly positive smooth eigenfunction, and the displayed derivative bounds pass to the limit.

For uniqueness, the ratio of two positive eigenfunctions for this
eigenvalue is a positive weighted average of its values at branch
images. At a maximum point, every branch image also attains the
maximum. Iterating gives the maximum at every word image of that
point. Uniform eventual contraction and uniform continuity then
make all word-image values from any other point converge uniformly
to the same maximum. The averaging identity forces the ratio to
be constant everywhere, and normalization fixes that constant.
\end{proof}
Using the first order derivative estimates
from Theorem \ref{thm: complex derivative estimates in Rn}
we can establish the following
\begin{cor}\label{cor: comparing values}
    Assume a positive function $v_t(x)$ satisfies \eqref{eq: derivative estimate Rn x1} and \eqref{eq: derivative estimate Rn xj}. Then
  for any $x,y\in H$, for a convex set $H\subset \mathbb{R}^d$,
    $$
    v_t(y)\le e^{\sqrt{3+d}|x-y|t}v_t(x).
    $$
\end{cor}
\begin{proof}
    For any $x,y\in H$ define
    $$
    \phi(s) = (1-s)x+sy,\quad s\in[0,1].
    $$
    Since $\phi(0)=x$ and $\phi(1)=y$, we have
    $$
    \begin{aligned}
  \log \frac{v_t(y)}{v_t(x)} &= \log \frac{v_t(\phi(1))}{v_t(\phi(0))}=\log{v_t(\phi(1))}-\log{v_t(\phi(0))}\\
  &=\int_0^1 \frac{d}{ds} \left( \log{v_t(\phi(s))}\right)ds
   =\int_0^1 \frac{\nabla v_t(\phi(s))}{v_t(\phi(s))}\cdot \phi'(s) ds\\
  &=\int_0^1 \frac{\nabla v_t(\phi(s))}{v_t(\phi(s))}\cdot(y-x) ds.
    \end{aligned}
    $$
    Thus,
    $$
 \left|\log \frac{v_t(y)}{v_t(x)}\right|  \le  \int_0^1 \frac{|\nabla v_t(\phi(s))|}{v_t(\phi(s))} ds|y-x|.
    $$
    Using the estimates \eqref{eq: derivative estimate Rn x1} and \eqref{eq: derivative estimate Rn xj}, we obtain
    $$
      \begin{aligned}
    \frac{|\nabla v_t(\phi(s))|}{v_t(\phi(s))}&=\sqrt{\left(\frac{D_{x_1} v_t(\phi(s)) }{v_t(\phi(s))}\right)^2+\left(\frac{D_{x_2} v_t(\phi(s)) }{v_t(\phi(s))}\right)^2+\cdots +\left(\frac{D_{x_d} v_t(\phi(s)) }{v_t(\phi(s))}\right)^2}\\
    &\le \sqrt{4t^2+t^2+\cdots+t^2} = \sqrt{3+d}t,
     \end{aligned}
    $$
    Thus,
    $$
     \left|\log \frac{v_t(y)}{v_t(x)}\right|  \le \sqrt{3+d}t |y-x|.
    $$
    Exponentiating, we obtain the result.
\end{proof}

\subsection{Numerical method in $\mathbb{R}^d$}

We have several ways of extending the above  1D  techniques to $\mathbb{R}^d$, $d\geq 2$ mainly dictated by the choice we partition the cuboid domain $H$ that contains $X$, for example we could use simplicial, prismatic or cuboid partitions, which correspond to  usual Lagrange or tensor type elements. The simplicial elements are geometrically flexible which may be important for various conformal iterated function systems, such as Apollonian sphere packing.
Tensor elements have more local degrees of freedom per element, but offer simpler data structures and point location, which motivates their use  in the current paper.

\subsubsection{Tensor continuous elements in $\mathbb{R}^d$}

A natural extension of 1D techniques developed in section \ref{sec: numerical falk nussbaum} to $\mathbb{R}^d$ situation  is to use tensor elements on cuboids. An arbitrary cuboid $[a_{x_1},b_{x_1}]\times \cdots \times [a_{x_d},b_{x_d}]$ we can partition in $x_1,\dots,x_d$ directions as
$$
a_{x_1}=x^1_1<\cdots<x^{L_1+1}_1=b_{x_1},\quad\cdots, \quad a_{x_d}=x^1_d<\cdots<x^{L_d+1}_d=b_{x_d}.
$$
Thus,
$$
H=[a_{x_1},b_{x_1}]\times \cdots \times [a_{x_d},b_{x_d}]=\cup_{k_1=1}^{L_1}\cdots\cup_{k_d=1}^{L_d}\tau_{k_1\dots k_d}
$$
with
$$
 \tau_{k_1\dots k_d}=[x_1^{k_1},x_1^{k_1+1}]\times \cdots\times[x_d^{k_d},x_d^{k_d+1}].
$$
In the piecewise multilinear tensor case any element from $S^1_{L_1\dots L_d}$ is uniquely determined by its  values at the nodes of  $\{x_1^{k_1},\dots,x_d^{k_d}\}_{{k_1},\dots,{k_d}=1}^{L_1+1,\dots,L_d+1}$ and there is no need to subdivide each element $ \tau_{k_1\dots,k_d}$ any further as for example for higher order approximations.  Similarly to the one dimensional case, we will use the standard nodal basis functions in this case
$$
\{\psi_{k_1\cdots k_d}(x_1,\dots,x_d)\}_{k_1,\dots,k_d=1}^{L_1+1,\dots,L_d+1}
$$
satisfying
$$
\psi_{k_1\cdots k_d}(x^{l_1}_1,\dots,x^{l_d}_d)=\delta_{k_1}^{l_1}\cdots \delta_{k_d}^{l_d}=
\begin{cases}
1\quad k_1=l_1,\dots,k_d=l_d\\
0\quad (k_1,\ldots,k_d)\ne(l_1,\ldots,l_d), \end{cases}
$$
for all $k_1,l_1=1,\dots, L_1+1$, $\dots$,  $k_d,l_d=1,\dots, L_d+1$.
The dimension of the space $S^1_{L_1\dots L_d}$ is $(L_1+1)\cdots(L_d+1)$.

Similarly to 1D case, for any $v\in C(H)$ we can define an interpolant operator $\mathcal{I}_{L_1\dots L_d}:C(H)\to S^1_{L_1\dots L_d}$ given by
\begin{equation}    \label{eq:Rd interpolant}
\mathcal{I}_{L_1\dots L_d}v(x_1,\dots,x_d)= \sum_{k_1=1}^{L_1+1}\cdots\sum_{k_d=1}^{L_d+1}  v(x_1^{k_1},\dots,x_d^{k_d})\psi_{k_1\dots k_d}(x_1,\dots,x_d).
\end{equation}
The operator $\mathcal{I}_{L_1\dots L_d}$ is linear and, for $v\in C^2(H)$, satisfies the following approximation estimate
\begin{equation}    \label{eq:Rd interpolant approximation local}
\begin{aligned}
\|\mathcal I_{L_1\dots L_d}v-v\|_{L^\infty(\tau_{k_1\dots,k_d})}
 &\le\frac12\sup_{s\in[x_1^{k_1},x_1^{k_1+1}]}
       |(s-x_1^{k_1})(x_1^{k_1+1}-s)|\cdot\|D^2_{x_1x_1}v\|_{L^\infty(\tau_{k_1\dots,k_d})}\\
&+\cdots\\
&+\frac12\sup_{s\in[x_d^{k_d},x_d^{k_d+1}]}
       |(s-x_d^{k_d})(x_d^{k_d+1}-s)|\cdot\|D^2_{x_dx_d}v\|_{L^\infty(\tau_{k_1\dots,k_d})}\\
&\le\frac18\sum_{j=1}^d h_{x_j,k_j}^2
       \|D^2_{x_jx_j}v\|_{L^\infty(\tau_{k_1\dots,k_d})},
\end{aligned}
\end{equation}
where
$$
h_{x_1,k_1}= |x_1^{k_1+1}-x_1^{k_1}|,\quad \cdots,\quad h_{x_d,k_d}= |x_d^{k_d+1}-x_d^{k_d}|.
$$
Thus if we denote by
$$
h_{x_1}=\max_{k_1}{h_{x_1,k_1}},\quad \cdots, \quad h_{x_d}=\max_{k_d}{h_{x_d,k_d}}
$$
taking the supremum over all intervals, we obtain
\begin{equation}    \label{eq:Rd interpolant approximation}
\|\mathcal{I}_{L_1\dots L_d}v-v\|_{L^\infty(H)}\le  \frac{1}{8}\left(h_{x_1}^2\|D^2_{x_1x_1}v\|_{L^\infty(H)}+\cdots+h_{x_d}^2\|D^2_{x_dx_d}v\|_{L^\infty(H)}\right).
\end{equation}

\subsection{Two sided estimates for $\mathbb{R}^d$ continued fraction IFS for finite alphabet $E$}

For simplicity, we use uniform cubic partitions of $H=[0,1]\times[-1/2,1/2]^{d-1}$, so for the rest of the section we consider a partition into uniform cubes of size $h$, i.e.
$$
h_{x_1,k_1}=\cdots=h_{x_d,k_d}=h_{x_1}=\cdots=h_{x_d}:=h.
$$
For any $(x_1,\cdots,x_d)\in[0,1]\times[-1/2,1/2]^{d-1}$ using \eqref{eq:Rd interpolant approximation local} and Corollary \ref{cor: comparing values}, we have
\begin{equation}\label{eq: interpolant error estimate Rd}
\begin{aligned}
 |v_t-\mathcal I_{L_1\dots L_d}v_t|(x)
 &\le\frac{h^2}{8}\sum_{j=1}^d\sup_{\tau}|D^2_{x_jx_j}v_t|\\
 &\le\frac{h^2}{8}\bigl(A_t+(d-1)B_t\bigr)\sup_{\tau}v_t\\
 &\le\frac{A_t+(d-1)B_t}{8}
       h^2e^{\sqrt{d(d+3)}th}v_t(x),\qquad x\in\tau.
\end{aligned}
\end{equation}
Here $\tau$ is the mesh cube containing $x$, of diameter
$\sqrt d\,h$, and all suprema in the pointwise estimate are local
to this cube. Thus, exactly as in the 1D case
 we are able to express the error between interpolant and function at arbitrary point $(x_1,\dots,x_d)$ in terms of the value of the function at exactly  the same point $(x_1,\dots,x_d)$, which is important in the following analysis.

Define a constant
$$
C_{t,h}:=\frac{A_t+(d-1)B_t}{8}h^2e^{\sqrt{d(d+3)}th}.
$$
Using the definition of $F_t$ and the estimate \eqref{eq: interpolant error estimate Rd}, we have
$$
\begin{aligned}
\left|F_t(v_t)-F_t(\mathcal{I}_{L_1\dots L_d}v_t)\right|(x)&=\left|F_t(v_t-\mathcal{I}_{L_1\dots L_d}v_t)(x)\right|\\
&\le\sum_{e\in E}\|\phi'_e(x)\|^t |v_t-\mathcal I_{L_1\dots L_d}v_t|(\phi_e(x))\\
&\le C_{t,h}\sum_{e \in E} \|\phi'_e(x_1,\dots,x_d)\|^t v_t(\phi_e(x_1,\dots,x_d))\\
&= C_{t,h}F_t(v_t)(x_1,\dots,x_d).
\end{aligned}
$$
Now provided $h$ is so small that $C_{t,h}<1$, the above estimate implies
\begin{equation*} %
 (1+C_{t,h})^{-1}F_t(\mathcal I_{L_1\dots L_d}v_t)(x)
 \le F_tv_t(x)\le(1-C_{t,h})^{-1}F_t(\mathcal I_{L_1\dots L_d}v_t)(x).
\end{equation*}
which gives us the desired two-sided estimate since $\mathcal{I}_{L_1\dots L_d}v_t\in S^1_{L_1\dots L_d}$. Suppressing some notation, we can rewrite the above estimate as
\begin{equation}\label{eq: two sides estimate in Rd}
(1+C_{t,h})^{-1} F_t(\mathcal{I}v_t)(x)\le F_t(v_t)(x)\le(1-C_{t,h})^{-1} F_t(\mathcal{I}v_t)(x),
\end{equation}
The absolute-value estimate proves both sides of the comparison;
in particular, before solving for $F_tv_t$, it reads
\[
 (1-C_{t,h})F_tv_t\le F_t\mathcal Iv_t
 \le(1+C_{t,h})F_tv_t.
\]
For $t\ge3/2$, the corrected constant coincides with
$(d+3)t(2t+1)h^2e^{\sqrt{d(d+3)}th}/16$.
For $t<3/2$, the term $B_t$ retains the negative transverse
second-derivative contribution.

To assemble the matrix, let $x_\mu$ and $x_\nu$ run over the mesh
nodes. Then
\[
 (M_t^h)_{\mu\nu}=\sum_{e\in E}|x_\mu+e|^{-2t}
                            \psi_\nu(\phi_e(x_\mu)).
\]
For each pair $(e,\mu)$, locate the cube containing
$\phi_e(x_\mu)$. Its $2^d$ tensor barycentric coefficients are
nonnegative and sum to one. They contribute the branch weight
$|x_\mu+e|^{-2t}$ to the $2^d$ corresponding columns in row $\mu$.
Evaluating the comparison at all nodes gives
\[
 (1-C_{t,h})\lambda_tu\le M_t^hu
 \le(1+C_{t,h})\lambda_tu,\qquad u_\nu=v_t(x_\nu)>0.
\]
Thus \eqref{eq: matrix spectral certificate} and
\eqref{eq: collatz certificate} apply in every dimension.

\subsection{Truncation of infinite alphabets estimates.}\label{sec: truncation rd}

For establishing the dimension spectrum results for  continued fractions IFS, it is sufficient to consider only finite alphabets. Naturally, we only need upper bounds for Hausdorff dimensions of the finite subsystems and lower bounds for various infinite subsystems (see Section \ref{sec: Dimension spectrum 2D}), which can be obtained by restricting the alphabet  to entries  in the ball of radius $R$ only, for $R$ sufficiently large, since  by positivity
$$
 \sum_{e \in E_d, \ |e| < R}  \frac{1}{|x+e|^{2t}}v_t(\phi_e(x))  \leq \sum_{e \in E_d}  \frac{1}{|x+e|^{2t}}v_t(\phi_e(x))
$$
for any $R\geq 1$ and $v_t\geq 0$. However, for obtaining sharp upper and lower bounds of Hausdorff dimensions of $\mathbb{R}^d$ continued fractions IFS, we require an estimate for the tail of Perron-Frobenius operator.
It is convenient to introduce the following notation
$$
E_{d,R}=\{e \in \N \times \Z^{d-1} :|e| \geq R\}.
$$
First, the eigenfunction in the tail is the eigenfunction of
the full operator, not an eigenfunction of the tail operator.
The radial restriction $|e|\ge R$ still permits $e_1=1$, so it
does not imply $e_1\ge R$. We therefore retain the full-alphabet
derivative bounds, rather than dividing their constants by $R$:
\begin{subequations}
\begin{equation}\label{eq: derivative estimate Rn x1 R}
 -2t\le\frac{D_{x_1}v_t(x)}{v_t(x)}\le0,
\end{equation}
\begin{equation}\label{eq: derivative estimate Rn xj R}
 \frac{|D_{x_j}v_t(x)|}{v_t(x)}\le t,\qquad j=2,\ldots,d,
\end{equation}
\begin{equation}\label{eq: derivative estimate Rn x1x1 R}
 \frac{|D^2_{x_1x_1}v_t(x)|}{v_t(x)}\le A_t,
\end{equation}
\begin{equation}\label{eq: derivative estimate Rn xjxj R}
 \frac{|D^2_{x_jx_j}v_t(x)|}{v_t(x)}\le B_t,\qquad j=2,\ldots,d.
\end{equation}
\end{subequations}
Accordingly, Corollary \ref{cor: comparing values} gives
\begin{equation}\label{eq: modified comparing values}
 e^{-\sqrt{d+3}t|x-y|}\le\frac{v_t(y)}{v_t(x)}
 \le e^{\sqrt{d+3}t|x-y|},\qquad x,y\in H.
\end{equation}
Notice that our numerical method is performed on the larger domain $H=[0,1]\times\left[-\frac{1}{2}, \frac{1}{2}\right]^{d-1}$ and not on $X$, which results in slightly larger constants for the tail estimates, since
\begin{equation}\label{eq: max of |x| on H}
\sup_{x \in H} |x|
= \sqrt{\,1 + \tfrac{d-1}{4}\,}
= \tfrac{\sqrt{\,d+3\,}}{2},
\end{equation}
and not 1 as would be in the case of $x\in X$.
   First we establish the following supplementary results.
\begin{lem}\label{lem: integral comparison on Zd}
Let $f:(0,\infty)\to[0,\infty)$ be nonincreasing, let
$c_d=\sqrt d/2$, and assume $R>2c_d$. Then
\[
 \int_{|x|\ge R+c_d}f(|x|+c_d)\,dx
 \le\sum_{\substack{m\in\mathbb Z^d\\|m|\ge R}}f(|m|)\le\int_{|x|\ge R-c_d}f(|x|-c_d)\,dx.
\]
\end{lem}
\begin{proof}
For each $m\in\mathbb Z^d$ with $|m|\ge R$,  denote by
\[
 Q_m=m+[-1/2,1/2]^d
\]
the unit cube centered at $m$. For every $x\in Q_m$,
\[
 |x|-c_d\le|m|\le|x|+c_d.
\]
Since $f$ is nonincreasing, this implies
\[
 f(|x|+c_d)\le f(|m|)\le f(|x|-c_d).
\]
Let $U_R=\bigcup_{|m|\ge R}Q_m$. These cubes have disjoint
interiors and volume one, and
\[
 \{|x|\ge R+c_d\}\subset U_R
 \subset\{|x|\ge R-c_d\}.
\]
Integrating the pointwise bounds over the cubes and using these
inclusions proves the result. The assumption $R>2c_d$ keeps
the argument $|x|-c_d$ positive in the upper integral.
The radial shifts in the integrands are part of the estimate.
\end{proof}
\begin{lem}\label{lem: application to e-2t}
Let
\[
 S(R)=\sum_{\substack{e\in\mathbb N\times\mathbb Z^{d-1}\\|e|\ge R}}
       |e|^{-2t},
\]
where $R>\sqrt d$ and $t>d/2$. For $1\le m\le d$, put
$c_m=\sqrt m/2$, $p=2t$, and
\[
\begin{aligned}
 L_m(R,p)&=\frac{\omega_m}{p-m}(R+c_m)^{m-p}
             \left(1+\frac{c_m}{R+c_m}\right)^{-p},\\
 U_m(R,p)&=\frac{\omega_m}{p-m}(R-c_m)^{m-p}
             \left(1-\frac{c_m}{R-c_m}\right)^{-p},
\end{aligned}
\]
where $\omega_m=2\pi^{m/2}/\Gamma(m/2)$ is the area of $S^{m-1}$.
Set $L_0=U_0=0$. Then
\[
\begin{gathered}
 S_l(R,t)\le S(R)\le S_u(R,t),\\
 S_l(R,t):=\max\left\{0,\frac{L_d(R,2t)-U_{d-1}(R,2t)}2\right\},\\
 S_u(R,t):=\frac{U_d(R,2t)-L_{d-1}(R,2t)}2.
\end{gathered}
\]
\end{lem}
\begin{proof}
Define the full lattice and boundary-hyperplane sums by
\[
 T_d(R)=\sum_{\substack{m\in\mathbb Z^d\\|m|\ge R}}|m|^{-2t},
 \qquad
 H_{d-1}(R)=\sum_{\substack{m'\in\mathbb Z^{d-1}\\|m'|\ge R}}|m'|^{-2t}.
\]
Reflection in the first coordinate gives the exact identity
\[
 S(R)=\tfrac12T_d(R)-\tfrac12H_{d-1}(R).
\]
For $d=1$, the hyperplane contains only the origin, which is
excluded by $R>0$, so its sum is zero.

Apply Lemma \ref{lem: integral comparison on Zd} in dimension $m$
to $f(r)=r^{-p}$. In polar coordinates this gives
\[
 \omega_m\int_{R+c_m}^{\infty}r^{m-1}(r+c_m)^{-p}\,dr
 \le T_m(R)
 \le\omega_m\int_{R-c_m}^{\infty}r^{m-1}(r-c_m)^{-p}\,dr.
\]
For $r\ge R+c_m$,
$r+c_m\le r(1+c_m/(R+c_m))$, whence
\[
\begin{aligned}
 \omega_m\int_{R+c_m}^{\infty}r^{m-1}(r+c_m)^{-p}\,dr
 &\ge\omega_m\left(1+\frac{c_m}{R+c_m}\right)^{-p}
             \int_{R+c_m}^{\infty}r^{m-1-p}\,dr\\
 &=L_m(R,p).
\end{aligned}
\]
Likewise, for $r\ge R-c_m>c_m$,
$r-c_m\ge r(1-c_m/(R-c_m))$, so
\[
\begin{aligned}
 \omega_m\int_{R-c_m}^{\infty}r^{m-1}(r-c_m)^{-p}\,dr
 &\le\omega_m\left(1-\frac{c_m}{R-c_m}\right)^{-p}
             \int_{R-c_m}^{\infty}r^{m-1-p}\,dr\\
 &=U_m(R,p).
\end{aligned}
\]
Thus $L_d\le T_d\le U_d$ and
$L_{d-1}\le H_{d-1}\le U_{d-1}$. Use the lower bound for
$T_d$ and the upper bound for the subtracted hyperplane sum to
bound $S(R)$ from below, and reverse the choices for the upper
bound. Since $S(R)\ge0$, its lower bound can be replaced by its
maximum with zero. This proves the displayed inequalities.
\end{proof}
Using the lemma above and \eqref{eq: modified comparing values}, we obtain upper and lower estimates for the tail of the Perron--Frobenius operator.
\begin{prop}[Upper and lower tail bounds]\label{prop: upper and lower bounds}
Let $E=E_d$, $t>d/2$, and
$R>\max\{\sqrt d,\rho_d\}$, where $\rho_d=\sqrt{d+3}/2$.
For every $x\in H$,
\begin{equation}\label{eq: upper and lower tail}
 C_{R,l}v_t(0)\le
 \sum_{\substack{e\in E_d\\|e|\ge R}}
      |x+e|^{-2t}v_t(\phi_e(x))
 \le C_{R,u}v_t(0),
\end{equation}
where the following explicit nonnegative constants are valid:
\[
\begin{aligned}
 C_{R,l}&=\exp\left(-\frac{\sqrt{d+3}t}{R-\rho_d}\right)
          \left(1+\frac{\rho_d}{R}\right)^{-2t}S_l(R,t),\\
 C_{R,u}&=\exp\left(\frac{\sqrt{d+3}t}{R-\rho_d}\right)
          \left(1-\frac{\rho_d}{R}\right)^{-2t}S_u(R,t).
\end{aligned}
\]
Under the same assumptions on $t$ and $R$, the upper bound applies to any subalphabet. Both bounds apply to a cofinite subalphabet when every
deleted digit satisfies $|e|<R$.
\end{prop}
\begin{proof}
For $x\in H$ we have $|x|\le\rho_d$. Thus for $|e|\ge R$,
\begin{equation}\label{eq: estimate for phi e on E_R}
 |\phi_e(x)|=\frac1{|x+e|}\le\frac1{R-\rho_d}.
\end{equation}
Since $\phi_e(x)$ and $0$ both belong to $H$,
\eqref{eq: modified comparing values} gives
\[
\begin{aligned}
 v_t(\phi_e(x))
 &\le v_t(0)\exp\bigl(\sqrt{d+3}t|\phi_e(x)|\bigr)
 \le v_t(0)\exp\left(\frac{\sqrt{d+3}t}{R-\rho_d}\right),\\
 v_t(\phi_e(x))
 &\ge v_t(0)\exp\bigl(-\sqrt{d+3}t|\phi_e(x)|\bigr)
 \ge v_t(0)\exp\left(-\frac{\sqrt{d+3}t}{R-\rho_d}\right).
\end{aligned}
\]
Consequently, with $\Lambda=\sqrt{d+3}t/(R-\rho_d)$,
\begin{equation}\label{fnest}
 v_t(0)e^{-\Lambda}\sum_{e\in E_{d,R}}|x+e|^{-2t}
 \le\sum_{e\in E_{d,R}}|x+e|^{-2t}v_t(\phi_e(x))
 \le v_t(0)e^{\Lambda}\sum_{e\in E_{d,R}}|x+e|^{-2t}.
\end{equation}
The triangle inequality gives
\[
 |e|-|x|\le|x+e|\le|e|+|x|.
\]
As $|e|\ge R$ and $|x|\le\rho_d<R$, this implies
\[
 |e|\left(1-\frac{\rho_d}{R}\right)
 \le|x+e|\le
 |e|\left(1+\frac{\rho_d}{R}\right).
\]
It follows that
\[
\begin{aligned}
 \sum_{e\in E_{d,R}}|x+e|^{-2t}
 &\le\left(1-\frac{\rho_d}{R}\right)^{-2t}
       \sum_{e\in E_{d,R}}|e|^{-2t}
 \le\left(1-\frac{\rho_d}{R}\right)^{-2t}S_u(R,t),\\
 \sum_{e\in E_{d,R}}|x+e|^{-2t}
 &\ge\left(1+\frac{\rho_d}{R}\right)^{-2t}
       \sum_{e\in E_{d,R}}|e|^{-2t}
 \ge\left(1+\frac{\rho_d}{R}\right)^{-2t}S_l(R,t).
\end{aligned}
\]
Combining these estimates with \eqref{fnest} proves the result.
For a subalphabet, omitting positive summands preserves the upper
bound. For a cofinite subalphabet whose deleted digits lie inside
the retained ball, the tail is identical to the full-alphabet tail.
\end{proof}

Thus, we have shown that for any $x\in H$ the Perron--Frobenius operator satisfies
$$
F_{t,R}v_t(x)+C_{R,l}v_t(0)\le
F_tv_t(x)\le F_{t,R}v_t(x)+C_{R,u}v_t(0)
$$
where $F_{t,R}$ is the truncated operator
$$
F_{t,R}v_t(x) =  \sum_{\substack{e\in E_d\\|e|<R}} \frac{1}{|x+e|^{2t}} v_t(\phi_e(x)),
$$
and the numbers $C_{R,l}$ and $C_{R,u}$ are
given in Proposition \ref{prop: upper and lower bounds}.

Applying \eqref{eq: interpolant error estimate Rd} to the
retained branches gives
$$
(1-C_{t,h})F_{t,R}v_t
\le F_{t,R}(\mathcal I v_t)
\le (1+C_{t,h})F_{t,R}v_t.
$$
Solving these inequalities and adding the tail bounds yields
\begin{equation}\label{eq: two sided estimate for infinite alphabet}
(1+C_{t,h})^{-1} F_{t,R}(\mathcal Iv_t)(x)+C_{R,l}v_t(0)
 \le F_tv_t(x)
 \le (1-C_{t,h})^{-1}F_{t,R}(\mathcal Iv_t)(x)+C_{R,u}v_t(0).
\end{equation}
Thus, in the case of an infinite alphabet, we also need to modify the column of the matrix corresponding to the node $x=0$ by adding $C_{R,u}$ and $C_{R,l}$, to obtain upper and lower bounds, respectively.

\begin{rem}
In the case of infinite alphabet, we have two sources of the error, one is due to discretization of the domain $H$ and the other is due to truncation of the alphabet $E$, namely on $h$ and $R$. The sizes of the matrices $\tilde{A}_t$ and $\tilde{B}_t$ only depend on  $h$ and not on $R$. The value of $R$ affects of course the entries of the matrices $\tilde{A}_t$ and $\tilde{B}_t$ and the time it takes to assemble  them. Ideally, one would like to choose a small $h$ and a large $R$ so  that both error contributions are roughly of similar size.
\end{rem}

For clarity, let $M_{t,R}^h$ be the matrix of
$\mathcal I_hF_{t,R}$, and assume that the origin is a mesh node.
Let $b_0$ be the coordinate vector of that node and $\mathbf1$ the
all-ones vector. With the convention that rows are evaluation
nodes, the two nonnegative matrices are
\[
 \widetilde A_t=M_{t,R}^h/(1+C_{t,h})+C_{R,l}\mathbf1b_0^{\mathsf T},
 \qquad
 \widetilde B_t=M_{t,R}^h/(1-C_{t,h})+C_{R,u}\mathbf1b_0^{\mathsf T},
\]
where $C_{t,h}<1$. The interpolation and tail comparisons give
\[
 \widetilde A_tu\le e^{P_E(t)}u\le\widetilde B_tu,
 \qquad u_\nu=v_t(x_\nu)>0.
\]
Thus
$r(\widetilde A_t)\le e^{P_E(t)}\le r(\widetilde B_t)$.
The tail correction is added to the origin column in every row.
The positive-vector inequalities \eqref{eq: collatz certificate},
with controlled numerical evaluation errors, give the required
matrix spectral bounds.

\subsection{Hausdorff dimensions of continued fractions IFS in $\mathbb{R}^d$ }
\medskip
In Table \ref{table: Hausdorff in Rd} we list the Hausdorff dimensions of continued fraction IFS in the dimensions two, three, and four.

\begin{table}[ht]
\caption{Verified Hausdorff dimension estimates.
For each row with endpoints $a<b$, the displayed $C_{t,h}$
is a common upper bound for the interpolation constants at
both endpoints. The displayed $C_{R,l}$ is a lower tail
coefficient at $t=a$, and $C_{R,u}$ is an upper tail
coefficient at $t=b$.}

\small
\setlength{\tabcolsep}{3pt}
\label{table: Hausdorff in Rd}
\centering
\vspace{.1in}
\begin{tabular}{|c|c|c||c|c|c|c|}
\hline
$\mathbb{R}^d$  & $h$ & $R$ & $C_{t,h}$ & $C_{R,u}$& $C_{R,l}$ &  dim. estimate \\
\hline
$d=2$ & $1/600$ & $400$ & $7.6651\times10^{-6}$ &
$6.6493\times10^{-5}$ & $6.2613\times10^{-5}$ &
$1.855824\pm2.4\times10^{-5}$\\
\hline
$d=3$ & $1/96$ & $50$ & $7.2423\times10^{-4}$ &
$9.1934\times10^{-4}$ & $4.3248\times10^{-4}$ &
$2.57817\pm8.2\times10^{-4}$\\
\hline
$d=4$ & $1/28$ & $16$ & $2.513894\times10^{-2}$ &
$2.212552\times10^{-2}$ & $1.133520\times10^{-3}$ &
$3.215\pm0.035$\\
\hline
\end{tabular}
\label{table: Hausdorff dimension estimates for varous example}
\end{table}

The enclosures were certified in Python using Arb interval
arithmetic and explicit floating-point rounding-error bounds.
The supplementary files contain the verification programs,
positive nodal witnesses, and certificate reports.

\subsection{The five-dimensional system.}
We can actually go further. For the full alphabet $E_5=\mathbb N\times\mathbb Z^4$, the same
method gives the rigorously certified enclosure
\[
 3.7<\dim_H J_{E_5}<3.9.
\]
For the parameters used below, the interpolation constant is
\[
 C_{t,h}=\frac{t(2t+1)}2h^2e^{\sqrt{40}th}.
\]
The lower certificate uses $h=1/24$ and $R=8$, with the valid
lower tail coefficient zero. The upper certificate uses $h=1/20$
and $R=14$, with the upper tail coefficient from the general
five-dimensional lattice bound. The tail correction is added after
dividing the retained matrix by $1+C_{t,h}$ or $1-C_{t,h}$.

\begin{table}[ht]
\centering\small
\setlength{\tabcolsep}{4pt}
\begin{tabular}{c c c c c c}
\hline
$t$ & $h$ & $R$ & $C_{t,h}$ & Tail coefficient & Ratio bound\\
\hline
3.7 & $1/24$ & 8 & 0.07152883 & 0 & $\ge 1.00549684$\\
3.9 & $1/20$ & 14 & 0.14725417 & 0.04073156 & $\le 0.99442916$\\
\hline
\end{tabular}
\caption{Verified endpoint inequalities in dimension five. The ratio
is bounded from below in the first row and from above in the second.
The displayed interpolation and upper tail constants are rounded
upwards. The displayed ratio bounds remain valid with these rounded
constants.}
\label{table:cf5d-certified-endpoints}
\end{table}

For positive witnesses $w^-$ and $w^+$, the first row proves
$\min_i(\widetilde A_{3.7}w^-)_i/w^-_i>1$, and the second proves
$\max_i(\widetilde B_{3.9}w^+)_i/w^+_i<1$.
Positive-matrix comparison therefore proves the stated enclosure.
The full alphabet and radial truncations are invariant under sign
changes and permutations of the four transverse coordinates.
Accordingly, the lower and upper checks use respectively 45,500 and
21,021 representative nodes, retaining all 75,183 and 1,313,925 signed
digits in the respective truncated alphabets. Exact rational tensor
geometry, Arb bounds at 128-bit precision, and explicit binary64
rounding-error bounds certify every required inequality. The positive
witnesses, verification programs and complete reports accompany the
computation.

\section{Dimension spectrum in $\mathbb{R}^3$} \label{sec: dimension spectrum in R3}

For the continued fraction IFS in $\mathbb{R}^3$ the maps are given by
$$
\phi_e({\bf x})=\frac{{\bf x}+e}{|{\bf x}+e|^2}
$$
for  $e\in E=\mathbb{N}\times \mathbb{Z}\times \mathbb{Z} $ and ${\bf x}=(x,y,z)$.

\subsection{Numerical method in 3D}

In this section we will illustrate the numerical method in the three dimensional setting in some detail. The four dimensional case we will leave to the reader.

\subsubsection{Tensor continuous elements in 3D}

In three dimensions we will adopt the more common coordinate names $x,y,z$ instead of $x_1,x_2,x_3$, this way we can avoid using superscripts. An arbitrary cuboid $[a_x,b_x]\times [a_y,b_y]\times [a_z,b_z]$ we can partition in $x$, $y$ and $z$ directions as
$$
\begin{gathered}
 a_x=x_1<\cdots<x_{L+1}=b_x,\qquad
 a_y=y_1<\cdots<y_{M+1}=b_y,\\
 a_z=z_1<\cdots<z_{N+1}=b_z.
\end{gathered}
$$
Thus,
$$
H=[a_x,b_x]\times [a_y,b_y]\times [a_z,b_z]=\cup_{k=1}^{L}\cup_{i=1}^{M}\cup_{j=1}^N\tau_{kij}
$$
with
$$
 \tau_{kij}=[x_k,x_{k+1}]\times [y_i,y_{i+1}]\times[z_j,z_{j+1}].
$$
In the piecewise trilinear case any element from $S^1_{LMN}$ is uniquely determined by its  values at the nodes of  $\{(x_k,y_i,z_j)\}_{k,i,j=1}^{L+1,M+1,N+1}$ and there is no need to subdivide each element $\tau_{kij}$ any further.  Similarly to the 1D case we will use the standard nodal basis functions in this case  $\{\psi_{kij}(x,y,z)\}_{k,i,j=1}^{L+1,M+1,N+1}$ satisfying
$$
\psi_{l,m,n}(x_k,y_i,z_j)=\delta_{k,l}\delta_{i,m}\delta_{j,n}=
\begin{cases}
1\quad k=l,i=m,j=n\\
0\quad(k,i,j)\ne(l,m,n), \end{cases}
$$
for all $k,l=1,2,\dots, L+1$, $i,m=1,2,\dots, M+1$, and  $j,n=1,2,\dots, N+1$.
The dimension of the space $S^1_{LMN}$ is $(L+1)(M+1)(N+1)$.

Similarly to 1D case, for any $v\in C(H)$ we can define an interpolant operator $\mathcal{I}_{LMN}:C(H)\to S^1_{LMN}$ given by
\begin{equation}    \label{eq:3D interpolant}
\mathcal{I}_{LMN}v(x,y,z)= \sum_{k=1}^{L+1}\sum_{i=1}^{M+1}\sum_{j=1}^{N+1}  v(x_k,y_i,z_j)\psi_{k,i,j}(x,y,z).
\end{equation}
The operator $\mathcal{I}_{LMN}$ is linear and, for $v\in C^2(H)$, satisfies the following approximation estimate
\begin{equation}    \label{eq:3D interpolant approximation local}
\begin{aligned}
\|\mathcal{I}_{LMN}v-v\|_{L^\infty(\tau_{kij})}&\le \frac{1}{2}\sup_{x\in \tau_{kij}}|(x-x_k)(x_{k+1}-x)| \|D^2_{xx}v\|_{L^\infty(\tau_{kij})}\\
&+\frac{1}{2}\sup_{y\in \tau_{kij}}|(y-y_i)(y_{i+1}-y)| \|D^2_{yy}v\|_{L^\infty(\tau_{kij})}\\
&+\frac{1}{2}\sup_{z\in \tau_{kij}}|(z-z_j)(z_{j+1}-z)| \|D^2_{zz}v\|_{L^\infty(\tau_{kij})}\\
&\le\frac18\Bigl(h_{x,k}^2\|D^2_{xx}v\|_{L^\infty(\tau_{kij})}
       +h_{y,i}^2\|D^2_{yy}v\|_{L^\infty(\tau_{kij})}+h_{z,j}^2\|D^2_{zz}v\|_{L^\infty(\tau_{kij})}\Bigr),
\end{aligned}
\end{equation}
where
$$
h_{x,k}= |x_{k+1}-x_k|\quad h_{y,i}= |y_{i+1}-y_i|\quad \text{and}\quad h_{z,j}= |z_{j+1}-z_j|.
$$
Thus if we denote by
$$
h_x=\max_k{h_{x,k}},\quad h_y=\max_i{h_{y,i}} \quad\text{and}\quad h_z=\max_j{h_{z,j}}
$$
taking the supremum over all elements, we obtain
\begin{equation}    \label{eq:3D interpolant approximation}
\|\mathcal{I}_{LMN}v-v\|_{L^\infty(H)}\le  \frac{1}{8}\left(h_{x}^2\|D^2_{xx}v\|_{L^\infty(H)}+h_{y}^2\|D^2_{yy}v\|_{L^\infty(H)}+h_{z}^2\|D^2_{zz}v\|_{L^\infty(H)}\right).
\end{equation}

\subsection{Two-sided estimates for 3D continued fraction IFS for finite alphabet $E$}
For simplicity, we use uniform cubic partitions of $H=[0,1]\times[-1/2,1/2]\times[-1/2,1/2]$, so for the rest of the section we consider a partition into uniform cubes of size $h$, i.e.
$$
h_{x,k}=h_{y,i}=h_{z,j}=h_x=h_y=h_z:=h.
$$
For any $(x,y,z)\in[0,1]\times[-1/2,1/2]\times[-1/2,1/2]$ using \eqref{eq:3D interpolant approximation local} and Corollary \ref{cor: comparing values}, we have
\begin{equation}\label{eq: interpolant estimate 3D}
\begin{aligned}
 |v_t-\mathcal I_{LMN}v_t|(x,y,z)
 &\le\frac{h^2}{8}\left(
 \sup_{\tau_{kij}}|D^2_{xx}v_t|
 +\sup_{\tau_{kij}}|D^2_{yy}v_t|
 +\sup_{\tau_{kij}}|D^2_{zz}v_t|\right)\\
 &\le\frac{h^2}{8}(A_t+2B_t)\sup_{\tau_{kij}}v_t\\
 &\le\frac{A_t+2B_t}{8}h^2e^{\sqrt{18}th}v_t(x,y,z),
 \qquad(x,y,z)\in\tau_{kij}.
\end{aligned}
\end{equation}
The cube containing $(x,y,z)$ has diameter $\sqrt3h$; all suprema
in this pointwise estimate are over that cube. Thus, exactly as in the 1D case
 we are able to express the error between interpolant and function at arbitrary point $(x,y,z)$ in terms of the value of the function at exactly  the same point $(x,y,z)$.
For $d=3$ the constant
$$
C_{t,h}:=\frac{A_t+2B_t}{8}h^2e^{3\sqrt{2}th}.
$$
Provided $C_{t,h}<1$, we have
\[
\frac{F_t(\mathcal I_{LMN}v_t)(x,y,z)}{1+C_{t,h}}
\le F_tv_t(x,y,z)
\le
\frac{F_t(\mathcal I_{LMN}v_t)(x,y,z)}{1-C_{t,h}},
\]
which gives us two-sided estimates by finite-dimensional operators
since $\mathcal I_{LMN}v_t\in S^1_{LMN}$. As in the preceding
sections, the absolute-value interpolation estimate proves both
sides. If $t\ge3/2$, the constant reduces to
$3t(2t+1)h^2e^{3\sqrt2th}/8$; otherwise $B_t$ retains its
definition as a maximum.

\subsection{Case of infinite alphabet $E$}
Using the truncated estimate \eqref{eq: two sided estimate for infinite alphabet}, we obtain the following two-sided estimate
\begin{equation}\label{eq: two sided estimate in 3D}
\begin{aligned}
 C_{R,l}v_t(0)+& F_{t,R}(\mathcal I_{LMN}v_t)(x,y,z)/(1+C_{t,h})
 \le F_tv_t(x,y,z),\\
 F_tv_t(x,y,z)
 &\le F_{t,R}(\mathcal I_{LMN}v_t)(x,y,z)/(1-C_{t,h})+C_{R,u}v_t(0),
\end{aligned}
\end{equation}
where $F_{t,R}$ retains $|e|<R$, while $|e|\ge R$ is the tail.
The constants must be the three-dimensional specialization of
Proposition \ref{prop: upper and lower bounds}. Explicitly, for
$t>3/2$ and $R>\sqrt3$, let $\rho_3=\sqrt6/2$ and use
$L_m(R,2t)$ and $U_m(R,2t)$ from Lemma
\ref{lem: application to e-2t}. Then
\[
\begin{aligned}
 C_{R,l}&=\exp\left(-\frac{\sqrt6t}{R-\sqrt6/2}\right)
  \left(1+\frac{\sqrt6}{2R}\right)^{-2t}
  \max\left\{0,\frac{L_3(R,2t)-U_2(R,2t)}2\right\},\\
 C_{R,u}&=\exp\left(\frac{\sqrt6t}{R-\sqrt6/2}\right)
  \left(1-\frac{\sqrt6}{2R}\right)^{-2t}
  \frac{U_3(R,2t)-L_2(R,2t)}2.
\end{aligned}
\]
Here $\omega_3=4\pi$, $\omega_2=2\pi$, $c_3=\sqrt3/2$,
and $c_2=\sqrt2/2$. This retains the hyperplane subtraction,
the shifted radial comparison, and the full eigenfunction
comparison used in the general-dimensional bounds.

\subsection{Exploring symmetry}

From the definition of
\[
\phi_{e}({\bf x}) = \frac{e + {\bf x}}{\|e + {\bf x}\|^2},
\qquad
\|e + {\bf x}\|^2 = (e_1 + x)^2 + (e_2 + y)^2 + (e_3 + z)^2
\]
and from the Perron--Frobenius operator, for the full alphabet
(or any subalphabet invariant under each of the following
reflections), uniqueness of the normalized positive eigenfunction
shows that $v_t$ is symmetric with respect to the reflections across the coordinate planes, i.e.
\[
(x,y,z) \to (x,-y,z), \qquad
(x,y,z) \to  (x,y,-z), \qquad
(x,y,z) \to (x,-y,-z),
\]
which can be used in the computations. This symmetry is not
available for an arbitrary subalphabet. In particular, deleting
$\{(1,0,-1),(1,-1,0)\}$ breaks both individual
coordinate-reflection symmetries.

Define
\[
D^{++} = [0,1]\times[0,\tfrac12]\times[0,\tfrac12],\quad {\text{and}}\quad E^{++}=\mathbb{N}\times\mathbb{Z}_{\ge0}\times\mathbb{Z}_{\ge0}.
\]
For a function $f$ on $D^{++}$, extend it evenly to $H$;
equivalently, evaluate it at $(x,|y|,|z|)$ after each branch image.
Then, for \(t>3/2\), this even extension, and \({\bf x}\in D^{++}\),
the Perron--Frobenius  operator can be rewritten as a sum over the reduced alphabet $E^{++}$, namely
\[
\begin{aligned}
&(F_t f)({\bf x})
=\sum_{e_1\ge 1}\;
    \underbrace{\|(e_1+x,\,y,\,z)\|^{-2t}\,
    f\!\big(\phi_{(e_1,0,0)}(x,y,z)\big)}_{\text{axis: }e_2=0,\;e_3=0}
\\[4pt]
&\quad+\sum_{e_1\ge 1}\sum_{e_2\ge 1}\underbrace{\left[\begin{aligned}&\|(e_1+x,\,e_2+y,\,z)\|^{-2t}\, f\!\big(\phi_{(e_1,e_2,0)}(x,y,z)\big)\\
 &+ \|(e_1+x,\,e_2-y,\,z)\|^{-2t}\, f\!\big(\phi_{(e_1,e_2,0)}(x,-y,z)\big)\end{aligned}\right]}_{\text{plane: } e_3=0}
\\[4pt]
&\quad+\sum_{e_1\ge 1}\sum_{e_3\ge 1}\underbrace{\left[\begin{aligned}&\|(e_1+x,\,y,\,e_3+z)\|^{-2t}\, f\!\big(\phi_{(e_1,0,e_3)}(x,y,z)\big)\\
 &+ \|(e_1+x,\,y,\,e_3-z)\|^{-2t}\, f\!\big(\phi_{(e_1,0,e_3)}(x,y,-z)\big)\end{aligned}\right]}_{\text{plane: } e_2=0}
\\[4pt]
&\quad+\sum_{e_1\ge 1}\sum_{e_2\ge 1}\sum_{e_3\ge 1}\Big[
    \|(e_1+x,\,e_2+y,\,e_3+z)\|^{-2t}\, f\!\big(\phi_{(e_1,e_2,e_3)}(x,y,z)\big)
\\[-1pt]
&\qquad
  + \|(e_1+x,\,e_2-y,\,e_3+z)\|^{-2t}\, f\!\big(\phi_{(e_1,e_2,e_3)}(x,-y,z)\big)
\\[-1pt]
&\qquad
  + \|(e_1+x,\,e_2+y,\,e_3-z)\|^{-2t}\, f\!\big(\phi_{(e_1,e_2,e_3)}(x,y,-z)\big)
\\[-1pt]
&\qquad
  + \|(e_1+x,\,e_2-y,\,e_3-z)\|^{-2t}\, f\!\big(\phi_{(e_1,e_2,e_3)}(x,-y,-z)\big)
  \Big].
\end{aligned}
\]
This reduces the stored physical domain by a factor of four and
groups digits into reflection orbits. The axis orbits have one
element, the coordinate-plane orbits two, and the remaining orbits
four. All orbit contributions in the displayed formula must retain
their own branch weights. For a nonsymmetric subsystem one uses
the full domain or only the reflections that preserve its alphabet.

\subsection{Dimension spectrum in $\mathbb{R}^3$}
 Write $h(A)=\dim_H J_A$ and
\[
 Q(e)=(2e_1+1)^2+4e_2^2+4e_3^2,
 \qquad \|D\phi_e\|_\infty=\frac4{(\sqrt{Q(e)}-1)^2}.
\]
We order the alphabet by increasing $Q$, resolving ties lexicographically. Enumerate $A=\{\alpha_k:k\ge1\}$ in the inherited order.
All prefixes used below end at complete shells. For a finite deleted set
$D\subset\{Q\le q\}$, put
\[
 A=E\setminus D,\qquad F(D,q)=\{e\in E:Q(e)\le q\}\setminus D,
 \qquad k_0=\#\{Q\le q\}-\#D.
\]
Thus $F(D,q)$ is exactly the initial segment of length $k_0$ of $A$.

We use the previously established distortion bound $K=4$ and the spectrum lemma.
For each row with endpoints $a<b$, the computations verify
$P_{F(D,q)}(a)<0$ and the spectrum norm-tail condition
\[
 4^{2b}\|D\phi_{\alpha_k}\|_\infty^b
 \le\sum_{n>k}\|D\phi_{\alpha_n}\|_\infty^b\quad(k\ge k_0+1).
\]
Except in the first row, they also verify $h(E\setminus D)>b$.
For each row other than the first, the spectrum lemma therefore gives
$[a,b]\subset DS(\mathcal S_E)$.
For the first row we instead use the ambient bound $h(E)\le3$, obtaining
$[a,h(E)]$; the lower pressure certificate in row~2 proves this interval
is nonempty. Each subsequent $b$ is exactly the preceding $a$.

The deleted sets in the table use the notation
\[
\begin{aligned}
 u&=(1,0,0),&v&=(2,0,0),\\
 \mathcal B&=\{(1,\pm1,0),(1,0,\pm1)\},&
 \mathcal C&=\{(1,\pm2,0),(1,0,\pm2)\},\\
 \mathcal T&=\{(1,0,-1),(1,-1,0)\}.&&
\end{aligned}
\]
All displayed endpoints are exact terminating decimals.
\begin{center}\small
\begin{tabular}{r l r r r r}
\hline
$j$ & $D_j$ & $b_j$ & $a_j$ & $q_j$ & $k_{0,j}$\\
\hline
1 & $\varnothing$ & 3.000000 & 2.573455 & 677 & 4092 \\
2 & $\varnothing$ & 2.573455 & 2.552329 & 257 & 887 \\
3 & $\{v\}$ & 2.552329 & 2.544331 & 245 & 826 \\
4 & $\mathcal C$ & 2.544331 & 2.517261 & 241 & 803 \\
5 & $\mathcal C\cup\{v\}$ & 2.517261 & 2.508270 & 229 & 738 \\
6 & $\mathcal T$ & 2.508270 & 2.475331 & 221 & 696 \\
7 & $\mathcal C\cup\{u\}$ & 2.475331 & 2.434000 & 205 & 605 \\
8 & $\mathcal B\cup\{v\}$ & 2.434000 & 2.390000 & 189 & 553 \\
9 & $\mathcal B\cup\{v\}$ & 2.390000 & 2.380000 & 173 & 469 \\
10 & $\mathcal B\cup\{v\}$ & 2.380000 & 2.375446 & 165 & 428 \\
11 & $\mathcal B\cup\mathcal C$ & 2.375446 & 2.344355 & 161 & 417 \\
12 & $\mathcal B\cup\{u\}$ & 2.344355 & 2.284032 & 149 & 360 \\
13 & $\mathcal B\cup\mathcal C\cup\{u,v\}$ & 2.284032 & 2.219045 & 129 & 291 \\
14 & $\{Q\le25\}$ & 2.219045 & 2.074668 & 109 & 202 \\
15 & $\{Q\le45\}$ & 2.074668 & 1.857000 & 77 & 73 \\

\hline
\end{tabular}\end{center}

For a grid of side $h=1/N$ the computations use
\[
 C_{t,h}=\frac{3t(2t+1)}8 h^2e^{3\sqrt2th}<1.
\]
The upper finite-prefix matrix is
$U_F(a)=M_F(a)/(1-C_{a,h})$.
For the cofinite lower comparison, retaining $|e|<R$, it is
\[
 L_{A,R}(b)=M_{A,R}(b)/(1+C_{b,h})+
 C_{R,l}(b)\mathbf1b_0^{\mathsf T},
\]
with the Section~7 lower lattice-tail coefficient, including the
hyperplane subtraction and eigenfunction variation factors.
The certified ratios in the next table satisfy
\[
 \max_i\frac{(U_F(a)w^+)_i}{w^+_i}\le\eta^+<1,
 \qquad
 \min_i\frac{(L_{A,R}(b)w^-)_i}{w^-_i}\ge\eta^->1.
\]
Upper ratio bounds have been rounded upwards and lower ratio bounds
downwards. Every node is checked. Only row~6 requires the full box;
the other deleted sets preserve both transverse reflections.
\begin{center}\small
\begin{tabular}{r r r r r r}
\hline
$j$ & $N_+$ & $N_-$ & $R$ & $\eta^+$ & $\eta^-$\\
\hline
1 & 32 & -- & -- & 0.99599819 & -- \\
2 & 32 & 48 & 24 & 0.99608513 & 1.00275791 \\
3 & 32 & 32 & 16 & 0.99606690 & 1.02138889 \\
4 & 32 & 32 & 24 & 0.99622283 & 1.00053065 \\
5 & 32 & 32 & 16 & 0.99620238 & 1.03500105 \\
6 & 32 & 48 & 16 & 0.99649474 & 1.00038627 \\
7 & 32 & 48 & 24 & 0.99576576 & 1.00373612 \\
8 & 32 & 32 & 16 & 0.99122488 & 1.00687280 \\
9 & 32 & 32 & 16 & 0.99665940 & 1.08288271 \\
10 & 32 & 32 & 16 & 0.99692862 & 1.10153867 \\
11 & 32 & 32 & 16 & 0.99709338 & 1.09270699 \\
12 & 32 & 32 & 16 & 0.99823478 & 1.04080361 \\
13 & 32 & 32 & 16 & 0.99831089 & 1.10555583 \\
14 & 32 & 32 & 16 & 0.99882810 & 1.07378575 \\
15 & 32 & 32 & 16 & 0.54862464 & 1.15407455 \\

\hline
\end{tabular}\end{center}

To verify all later norm-tail inequalities, let
$c_Q=\#\{e:Q(e)=Q\}$ and $w_b(Q)=(4/(\sqrt Q-1)^2)^b$.
At each realized shell $Q>q$ the sufficient test is
\[
 4^{2b}w_b(Q)\le\sum_{Q'>Q}c_{Q'}w_b(Q').
\]
It checks the last member of each tied shell, which has the smallest
remaining tail. Exact integer shell counts and Arb arithmetic verify
every shell through $Q=4L^2$, with $L=128$; the omitted tail is bounded
below by the Section~7 lower lattice bound at radius $L+1/2$.
For the infinite completion put $p=2b$ and
\[
 a_L=\frac12\left[\frac{4\pi}{p-3}(1+\sqrt3/L)^{-p}
 -\frac{2\pi}{(p-2)L}(1-\sqrt2/L)^{-p}\right].
\]
For $r=\sqrt Q/2\ge L$, every digit with $|e|\ge r$ lies later in
the $Q$ order and contributes at least $|e|^{-p}$. The lattice bounds
give a suffix sum at least $a_Lr^{3-p}$. Hence it suffices to verify
\[
 a_LL^3(1-1/(2L))^p/4^{2b}>1.
\]
Arb verifies this inequality at every exponent in the chain.

For the terminal interval, let $A_*=E\setminus\{Q\le45\}$,
which deletes exactly 50 digits. The same all-index tail check holds
at $\tau=1.857$ beyond $Q=45$. Moreover, the finite subsystem
$F_*=\{49\le Q\le400\}$ has 1715 digits and satisfies the verified bound
\[
 \sum_{e\in F_*}\inf_{x\in X}\|D\phi_e(x)\|^{\tau}
 =\sum_{e\in F_*}\left(\frac4{(\sqrt{Q(e)}+1)^2}\right)^{1.857}
 >1.12624>1.
\]
Thus $h(A_*)>1.857$. Its initial one-map subsystem has pressure zero
at exponent zero. Applying the spectrum lemma with $k_0=1$,
$t_1=0$, and $t_2=1.857$ gives
$[0,1.857]\subset DS(\mathcal S_{A_*})$.
Combining this with the preceding chain and using subsystem monotonicity yields
\[
 DS(\mathcal S_E)=[0,h(E)].
\]

The pressure certificates use exact integer rational grid geometry,
128-bit Arb bounds for scalar powers and constants, and explicit
binary64 rounding-error bounds for positive sums. Floating eigenvectors
are frozen positive witnesses, not assumed eigenvectors. An independent
replay recomputes all inequalities from these witnesses. This computation
was performed in Python.


\begin{thebibliography}{10}

\bibitem{ahlfors1986mobius}
{\sc L.~V. Ahlfors}, {\em M{\"o}bius transformations in {$\mathbb{R}^n$}
  expressed through {$2\times2$} matrices of {Clifford} numbers}, Complex
  Variables Theory Appl., 5 (1986), pp.~215--224.

\bibitem{Babenko_1978}
{\sc K.~I. Babenko and S.~P. Jur'ev}, {\em Discretization of a problem of
  {G}auss}, Dokl. Akad. Nauk SSSR, 240 (1978), pp.~1273--1276.

\bibitem{beardon2003continued}
{\sc A.~F. Beardon}, {\em Continued fractions, {M}{\"o}bius transformations and
  {C}lifford algebras}, Bulletin of the London Mathematical Society, 35 (2003),
  pp.~302--308.

\bibitem{bourgain2014zaremba}
{\sc J.~Bourgain and A.~Kontorovich}, {\em On {Zaremba}'s conjecture}, Annals
  of Mathematics, 180 (2014), pp.~137--196.

\bibitem{bu1}
{\sc R.~T. Bumby}, {\em Hausdorff dimensions of {C}antor sets}, J. Reine Angew.
  Math., 331 (1982), pp.~192--206.

\bibitem{bu2}
\leavevmode\vrule height 2pt depth -1.6pt width 23pt, {\em Hausdorff dimension
  of sets arising in number theory}, in Number theory ({N}ew {Y}ork, 1983--84),
  vol.~1135 of Lecture Notes in Math., Springer, Berlin, 1985, pp.~1--8.

\bibitem{Chousionis_Leykekhman_Urbanski_2019}
{\sc V.~Chousionis, D.~Leykekhman, and M.~Urba\'nski}, {\em The dimension
  spectrum of conformal graph directed {M}arkov systems}, Selecta Math. (N.S.),
  25 (2019), pp.~Paper No. 40, 74.

\bibitem{Chousionis_Leykekhman_Urbanski_2020}
{\sc V.~Chousionis, D.~Leykekhman, and M.~Urba\'{n}ski}, {\em On the dimension
  spectrum of infinite subsystems of continued fractions}, Trans. Amer. Math.
  Soc., 373 (2020), pp.~1009--1042.

\bibitem{chousionis2025rigoroushausdorffdimensionestimates}
{\sc V.~Chousionis, D.~Leykekhman, M.~Urba{\'n}ski, and E.~Wendt}, {\em
  Rigorous {Hausdorff} dimension estimates for conformal fractals}, 2024.
\newblock arXiv:2408.06330.

\bibitem{chousionis2025dimensionspectrum}
\leavevmode\vrule height 2pt depth -1.6pt width 23pt, {\em The dimension
  spectrum of the infinitely generated {Apollonian} gasket}, Ergodic Theory and
  Dynamical Systems, 46 (2026), pp.~2702--2725.

\bibitem{CTU}
{\sc V.~Chousionis, J.~Tyson, and M.~Urba\'{n}ski}, {\em Conformal graph
  directed {M}arkov systems on {C}arnot groups}, Mem. Amer. Math. Soc., 266
  (2020), pp.~viii+155.

\bibitem{cu1}
{\sc T.~W. Cusick}, {\em Continuants with bounded digits}, Mathematika, 24
  (1977), pp.~166--172.

\bibitem{cu2}
\leavevmode\vrule height 2pt depth -1.6pt width 23pt, {\em Continuants with
  bounded digits. {II}}, Mathematika, 25 (1978), pp.~107--109.

\bibitem{cu3}
\leavevmode\vrule height 2pt depth -1.6pt width 23pt, {\em Continuants with
  bounded digits. {III}}, Monatsh. Math., 99 (1985), pp.~105--109.

\bibitem{falk2018c}
{\sc R.~S. Falk and R.~D. Nussbaum}, {\em ${C}^{m}$ eigenfunctions of
  {P}erron--{F}robenius operators and a new approach to numerical computation
  of {H}ausdorff dimension: applications in $\mathbb{R}^1$}, Journal of Fractal
  Geometry, 5 (2018), pp.~279--337.

\bibitem{falk2018new}
\leavevmode\vrule height 2pt depth -1.6pt width 23pt, {\em A new approach to
  numerical computation of {H}ausdorff dimension of iterated function systems:
  applications to complex continued fractions}, Integral Equations and Operator
  Theory, 90 (2018).
\newblock Paper No. 61.

\bibitem{falk2021hidden}
{\sc R.~S. Falk and R.~D. Nussbaum}, {\em Hidden positivity and a new approach
  to numerical computation of {Hausdorff} dimension: higher order methods},
  Journal of Fractal Geometry, 9 (2022), pp.~23--72.

\bibitem{good}
{\sc I.~J. Good}, {\em The fractional dimensional theory of continued
  fractions}, Proc. Cambridge Philos. Soc., 37 (1941), pp.~199--228.

\bibitem{hen1}
{\sc D.~Hensley}, {\em The {H}ausdorff dimensions of some continued fraction
  {C}antor sets}, J. Number Theory, 33 (1989), pp.~182--198.

\bibitem{hentex}
{\sc D.~Hensley}, {\em A polynomial time algorithm for the {H}ausdorff
  dimension of continued fraction {C}antor sets}, J. Number Theory, 58 (1996),
  pp.~9--45.

\bibitem{henbook}
{\sc D.~Hensley}, {\em Continued fractions}, World Scientific Publishing Co.
  Pte. Ltd., Hackensack, NJ, 2006.

\bibitem{hen2}
\leavevmode\vrule height 2pt depth -1.6pt width 23pt, {\em Continued fractions,
  {C}antor sets, {H}ausdorff dimension, and transfer operators and their
  analytic extension}, Discrete Contin. Dyn. Syst., 32 (2012), pp.~2417--2436.

\bibitem{huang}
{\sc S.~Huang}, {\em An improvement to {Z}aremba's conjecture}, Geom. Funct.
  Anal., 25 (2015), pp.~860--914.

\bibitem{HutchinsonJ_1981}
{\sc J.~E. Hutchinson}, {\em Fractals and self-similarity}, Indiana Univ. Math.
  J., 30 (1981), pp.~713--747.

\bibitem{jarnik}
{\sc V.~Jarn{\'i}k}, {\em Zur metrischen {Theorie} der diophantischen
  {Approximationen}}, Prace Matematyczno-Fizyczne, 36 (1928--1929),
  pp.~91--106.

\bibitem{jenktexan}
{\sc O.~Jenkinson}, {\em On the density of {H}ausdorff dimensions of bounded
  type continued fraction sets: the {T}exan conjecture}, Stoch. Dyn., 4 (2004),
  pp.~63--76.

\bibitem{jenkinson2018rigorous}
{\sc O.~Jenkinson and M.~Pollicott}, {\em Rigorous effective bounds on the
  hausdorff dimension of continued fraction cantor sets: a hundred decimal
  digits for the dimension of e2}, Advances in Mathematics, 325 (2018),
  pp.~87--115.

\bibitem{KZ}
{\sc M.~Kesseb{\"o}hmer and S.~Zhu}, {\em Dimension sets for infinite {IFS}s:
  the {Texan} conjecture}, Journal of Number Theory, 116 (2006), pp.~230--246.

\bibitem{Mauldin_Urbanski_1996}
{\sc R.~D. Mauldin and M.~Urba\'nski}, {\em Dimensions and measures in infinite
  iterated function systems}, Proc. London Math. Soc. (3), 73 (1996),
  pp.~105--154.

\bibitem{mutex}
{\sc R.~D. Mauldin and M.~Urba{\'n}ski}, {\em Conformal iterated function
  systems with applications to the geometry of continued fractions},
  Transactions of the American Mathematical Society, 351 (1999),
  pp.~4995--5025.

\bibitem{Mauldin_Urbanski_2003}
{\sc R.~D. Mauldin and M.~Urba\'{n}ski}, {\em Graph directed {M}arkov systems},
  vol.~148 of Cambridge Tracts in Mathematics, Cambridge University Press,
  Cambridge, 2003.
\newblock Geometry and dynamics of limit sets.

\bibitem{Pollicott_Vytnova_2022}
{\sc M.~Pollicott and P.~Vytnova}, {\em Hausdorff dimension estimates applied
  to {L}agrange and {M}arkov spectra, {Z}aremba theory, and limit sets of
  {F}uchsian groups}, Trans. Amer. Math. Soc. Ser. B, 9 (2022), pp.~1102--1159.

\bibitem{UrbanskiRoyMunday+2022}
{\sc M.~Urba{\'n}ski, M.~Roy, and S.~Munday}, {\em Volume 2 Finer Thermodynamic
  Formalism -- Distance Expanding Maps and Countable State Subshifts of Finite
  Type, Conformal GDMSs, Lasota-Yorke Maps and Fractal Geometry}, De Gruyter,
  Berlin, Boston, 2022.

\bibitem{waterman1993mobius}
{\sc P.~L. Waterman}, {\em M{\"o}bius transformations in several dimensions},
  Advances in Mathematics, 101 (1993), pp.~87--113.

\end{thebibliography}
\end{document}